\documentclass[pdflatex,sn-mathphys-num]{sn-jnl}

\usepackage[T1]{fontenc}
\usepackage{lmodern}
\usepackage{amsmath, amssymb, amsthm}
\usepackage{graphicx}
\usepackage{xcolor}
\usepackage{fancyvrb}
\usepackage{upquote}
\usepackage{tikz}
\usetikzlibrary{positioning,arrows.meta,fit}
\usepackage{bm}
\usepackage{booktabs}
\usepackage{array}

\theoremstyle{thmstyleone}
\newtheorem{proposition}{Proposition}
\newtheorem{lemma}{Lemma}

\graphicspath{{./}}
\newcommand{\pkg}[1]{\textsf{#1}}
\newcommand{\code}[1]{\texttt{#1}}
\makeatletter
\providecommand*{\doi}{}\renewcommand*{\doi}{\begingroup\catcode`\_=12 \cla@doi}
\newcommand*{\cla@doi}[1]{\href{https://doi.org/#1}{doi:#1}\endgroup}
\makeatother
\newenvironment{codeblock}{\par\medskip}{\par\medskip}
\DefineVerbatimEnvironment{codeinput}{Verbatim}{fontsize=\small,formatcom=\color[rgb]{0,0,0.56}}
\DefineVerbatimEnvironment{codeoutput}{Verbatim}{fontsize=\small}
\definecolor{codeinput}{rgb}{0,0,0.56}
\newcommand{\listinginput}[2]{%
  \IfFileExists{listings/#2}{\VerbatimInput[#1]{listings/#2}}{\VerbatimInput[#1]{#2}}}
\newcommand{\codefile}[1]{\listinginput{fontsize=\small,formatcom=\color{codeinput}}{#1.py}}
\newcommand{\outputfile}[1]{\listinginput{fontsize=\small}{#1.out}}

\newcommand{\R}{\mathbb{R}}
\newcommand{\Sig}{\Sigma}
\newcommand{\F}{\mathcal{F}}        
\newcommand{\B}{\mathcal{B}}        
\newcommand{\Sset}{\mathcal{S}}     
\newcommand{\lb}{\ell}              
\newcommand{\ub}{u}                 
\newcommand{\trans}{^{\top}}
\newcommand{\inv}{^{-1}}

\newcommand{\repourl}{https://github.com/cvxgrp/cvxcla}
\newcommand{\pypiurl}{https://pypi.org/project/cvxcla/3.1.3/}
\newcommand{\srcref}{v3.1.3}
\newcommand{\srcfile}[2]{\href{\repourl/blob/\srcref/#1}{\texttt{#2}}}
\newcommand{\replurl}{https://github.com/Jebel-Quant/lasso}
\newcommand{\replref}{cla-mpc-v3}
\newcommand{\replfile}[2]{\href{\replurl/blob/\replref/preprints/cla/#1}{\texttt{#2}}}
\newcommand{\repltree}{\href{\replurl/tree/\replref/preprints/cla}{\nolinkurl{https://github.com/Jebel-Quant/lasso/tree/cla-mpc-v3/preprints/cla}}}
\newcommand{\target}[1]{\replfile{make_figures.py}{make\_figures.py~#1}}

\begin{document}

\title[cvxcla: an operator-based critical line algorithm for the exact mean--variance frontier]{\pkg{cvxcla}: an operator-based critical line algorithm for the exact mean--variance frontier}

\author*{\fnm{Thomas} \sur{Schmelzer}}\email{thomas@jqr.ae}
\affil*{\orgname{Jebel Quant Research}, \orgaddress{\city{Abu Dhabi}, \country{United Arab Emirates}}}

\abstract{
\pkg{cvxcla} is an open-source Python implementation of Markowitz's Critical Line
Algorithm (CLA). It returns the \emph{entire} mean--variance efficient frontier as a
finite list of turning points, exact to round-off. At a degenerate critical value, where
several constraints change status at once, the walk needs no auxiliary quadratic
program. We show that its own lowest-index event is Murty's least-index principal pivot
on the problem that fixes the next segment. For a positive-definite covariance the walk
therefore terminates in exact arithmetic whenever the active constraints are linearly
independent, and under a
gross-exposure cap a trace that completes loses no turning point. Outside these
assumptions (a singular covariance, dependent constraints at a tie, ties at which the
cap does not bind with a positive multiplier) termination is safeguarded but not proved. A revisited partition, or
a trace that fails the closing optimality check, stops with an error instead of
returning a frontier. The loop uses the covariance only through a five-member operator
protocol, which makes dense, diagonal-plus-low-rank, data-matrix and user-written
backends interchangeable. Box bounds, linear equalities and inequalities, and the cap
are supported. To our knowledge no other openly available CLA accepts that cap or takes
the covariance as an operator. An independent Karush--Kuhn--Tucker certificate checks
the traces. The most favourable case is a synthetic factor market of 2560 assets that
all turn free. There the factor backend traces all 2561 turning points in under a
second, about 6 times faster than an incremental dense trace and with about a fiftieth
of the dense trace's working memory. The fastest general solver takes twice as long for a grid of only 100
approximate portfolios. A grid as fine as the trace would take about 50 times as long,
and still about 5 times as long on 14 processes. On a factor model of the S\&P~500 few
assets are free at once. The factor backend gains only about 1.6 times there, but the exact
frontier costs 30 times less than a grid of 100 portfolios.
}



\maketitle

\section{Introduction}

\begin{figure}[t]
\centering
\includegraphics[width=0.65\textwidth]{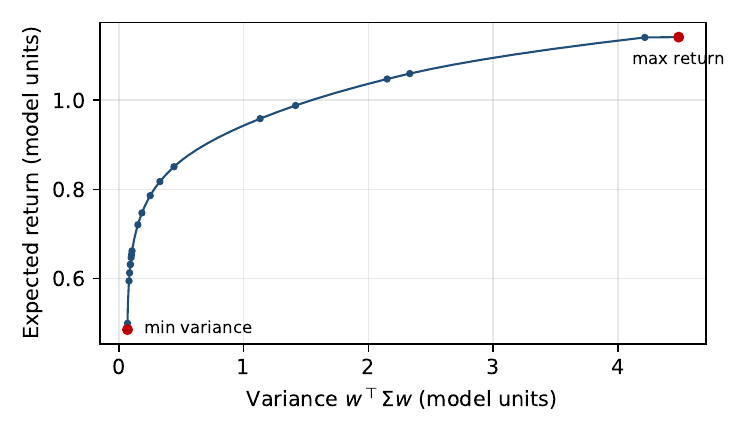}
\caption{The efficient frontier of a $20$-asset long-only problem, traced exactly by
\pkg{cvxcla} as $21$ turning points ($20$ distinct portfolios), plotted as return against variance, in which each
segment between turning points is an arc of a parabola (\target{frontier}). The
empirical figures use volatility, as is usual in practice.}
\label{fig:frontier}
\end{figure}

The mean--variance problem \citep{markowitz1952} chooses weights for $n$ assets that
minimize risk for a given expected return. Sweeping the return traces the
\emph{efficient frontier}. The Critical Line Algorithm (CLA) of
\citet{markowitz1956, markowitz1959} returns this frontier \emph{exactly and in full}.
Its output is a finite list of \emph{turning points}, between which the frontier is
known in closed form, so nothing is discretized or re-optimized.
\citet{markowitz2000} give the canonical description and a reference implementation.
\citet{perold1984}, \citet{stein2008} and \citet{hirschberger2010} develop large-scale
and active-set variants, \citet{niedermayer2010} describe a fast implementation, and
\citet{markowitz2021} review the method and extend it to mean--semivariance.

In optimization terms the CLA solves a parametric quadratic program. \citet{wolfe1959}
adapted the simplex method to quadratic programs, and \citet{ritter1962} gave an early
parametric method. \citet{best1996} proposed a parametric active-set algorithm, which
\citet{best2010} apply to portfolios. Active-set methods such as the dual method of
\citet{goldfarb1983} likewise update their factorizations as constraints enter and
leave, and homotopy methods trace the LASSO path one breakpoint at a time
\citep{osborne2000, efron2004}. In software the closest alternative is \pkg{qpOASES}
\citep{ferreau2014}, a general parametric QP solver. Hot-started along the frontier, it
walks the same path as the CLA. But it takes the Hessian as a matrix, the user has to
rewrite a gross-exposure cap for it, and through \pkg{CasADi} it returns the end of the
path without the turning points (Section~\ref{sec:qpoases}).

All of these methods meet \emph{degenerate critical values}, where several constraints
change status at once and a naive rule can cycle. \citet{arseneau1999} resolve such
values with an auxiliary quadratic program. They also report that an unmodified
parametric method cycles on the dual of the mean--variance problem.

Classical CLA implementations take the covariance as a dense matrix. For a large
universe it usually has more structure. Multi-factor risk models, which generalize the
single-index model \citep{sharpe1963}, write it as a diagonal plus a low-rank term, and
the large-scale methods above exploit such structure through incremental
factorizations, sparsity, or pivoting tied to an explicit matrix.

\pkg{cvxcla} computes the same turning points as any CLA. What this paper adds is
chiefly two things. The first is a proof that at a degenerate critical value the walk's
ordinary events, taken lowest index first, \emph{are} Murty's least-index pivoting rule.
The second is a walk that never needs the covariance as a matrix, also under a
gross-exposure cap. A separate linear-algebra layer holds the operator protocol and
its backends, and the frontier algorithm sits on top of it
(Section~\ref{sec:operators}). The link between the CLA and the constrained LASSO is
treated elsewhere
\citep{schmelzer2026perspective,schmelzer2026lasso,schmelzer2026constrained}. Here we
present the algorithm and its implementation.

\paragraph{Contributions.}
The first two contributions are algorithmic and rest on proofs. The other two are
computational and rest on the experiments and the code.
\begin{enumerate}\setlength{\itemsep}{2pt}
\item \textbf{Ties resolved by the walk's own events.} When several constraints change
status at one critical value, the slope of the next segment solves a strictly convex
direction problem, which \citet{arseneau1999} solve as a separate quadratic program.
Proposition~\ref{prop:termination} shows that this solve is unnecessary. Each event the
walk detects (a weight reaching or leaving a bound, a row of $G$ binding or releasing)
pivots one complementary pair of the direction problem (Table~\ref{tab:pivots}). The
walk's ordinary lowest-index single flip is therefore Murty's least-index principal
pivoting rule \citep{murty1974}. Least-index rules for degenerate quadratic programs go
back to \citet{chang1980}, and the CLA is known to be parametric principal pivoting
\citep{cottle2010}. What is new is the proof that the walk's own events already
implement the rule. When $\Sig$ is positive definite and the active constraints are
linearly independent, the trace is deterministic and finite without an auxiliary solver or a perturbation
(Section~\ref{sec:bland}).
\item \textbf{The gross-exposure lift on any backend.} The cap $\lVert w\rVert_1 \le c$
is lifted into long and short legs. The construction is that of
\citet{jacobs2005,jacobs2006}, who give a condition under which a long-only factor or
scenario code returns the right long--short frontier. \pkg{cvxcla} performs the lift
inside the loop and serves the lifted problem on any backend without forming its
covariance. Proposition~\ref{prop:lift} shows that a walk that completes loses no
turning point (Section~\ref{sec:leverage}). The cap combines with box bounds and general
linear constraints $Aw = b$, $Gw \le h$ (Section~\ref{sec:ineq}). Some open CLAs accept
general linear rows, but none accepts the cap.
\item \textbf{A matrix-free CLA.} The loop reaches the covariance only through the five
members of the \code{QuadraticForm} protocol (Section~\ref{sec:operators}). This holds
even in the three steps where a CLA usually needs the matrix: the start on a face of
tied maximum returns, the lift of a gross-exposure cap, and the guard against a singular
free block. \citet{perold1984} and \citet{jacobs2005} build a factor or scenario model
into the problem through extra variables and run a program specialized to that model.
In \pkg{cvxcla} the structure belongs to an exchangeable backend instead. Dense, factor,
data-matrix and user-written backends run the same loop and return the same turning
points. A diagonal-plus-low-rank backend never forms an $n\times n$ matrix, even for the
lifted problem; only when a free block is numerically singular does it form one the size
of the free set (Section~\ref{sec:degeneracy}). Its gain over the dense backends grows with the number of
free assets, from $1.6\times$ on the S\&P~500 to $6\times$ over an incremental dense
trace where all $2560$ assets of a factor market turn free (Section~\ref{sec:experiment}).
\item \textbf{A tested implementation.} Some cases lie outside the assumptions of
Proposition~\ref{prop:termination}: a singular covariance, dependent constraints at a
tie, and ties at which a gross-exposure cap does not bind with a positive multiplier.
For them termination is
safeguarded but not proved. A partition revisited at one $\lambda$ stops the trace, a
trace that fails its closing optimality check is refused, and an iteration cap bounds
every walk (Table~\ref{tab:coverage}). Every turning point is checked for feasibility as
it is found. An independent KKT certificate checks the traces of
Section~\ref{sec:exactness}, and unsupported inputs stop with an error that names the
cause (Section~\ref{sec:errors}). A replication script regenerates every figure and
number.
\end{enumerate}
Table~\ref{tab:compare} sets these capabilities against the alternatives. The R package
\pkg{CLA} \citep{rcla} and the \code{CLA} of \pkg{PyPortfolioOpt}, the two open CLAs that
Section~\ref{sec:existing} compares with \pkg{cvxcla}, accept box bounds and one budget
row on a dense covariance. A search in December 2026 found nine more (Section~S5.1 of
the supplementary material), among them the Fortran code of \citet{niedermayer2007}.
Some of them accept general linear constraints. All take the covariance as an explicit
matrix, and none accepts a gross-exposure cap. We found no public implementation of the
large-scale methods of \citet{perold1984}, \citet{stein2008}, \citet{hirschberger2010}
and \citet{jacobs2005}, which build a factor model into the problem. To our knowledge
no other openly available CLA accepts a gross-exposure cap or takes the covariance as an
operator.

\begin{table}[t]
\centering
\small
\setlength{\tabcolsep}{4pt}
\renewcommand{\arraystretch}{1.5}
\newcolumntype{L}[1]{>{\raggedright\arraybackslash}p{#1}}
\begin{tabular}{L{0.20\textwidth}L{0.20\textwidth}L{0.15\textwidth}L{0.18\textwidth}L{0.14\textwidth}}
\hline
Software & Output & Covariance & Constraints & Gross cap \\
\hline
\pkg{CLA} (R) & turning points & dense matrix & box bounds, one budget row & no \\
\pkg{PyPortfolioOpt} & turning points & dense matrix & box bounds, one budget row & no \\
nine other open CLAs (Section~S5.1) & turning points & dense matrix & box bounds; some general linear & no \\
QP over a $\lambda$ grid & one portfolio per grid point & as the solver accepts it & any convex & reformulated \\
\pkg{qpOASES} via \pkg{CasADi} & path followed, endpoint returned & matrix & general linear & reformulated \\
\pkg{cvxcla} & every turning point & any operator & box bounds, $Aw=b$, $Gw\le h$ & native lift \\
\hline
\end{tabular}
\caption{What each route to the mean--variance frontier delivers. Section~\ref{sec:experiment}
compares all but the R package and the nine other open CLAs; Section~S5 of the
supplementary material compares the R package. ``Gross cap'' is $\lVert w\rVert_1 \le c$; ``reformulated''
means the user adds auxiliary variables, ``native lift'' that \pkg{cvxcla} does it
(Section~\ref{sec:leverage}). \pkg{qpOASES} passes the same turning points but
\pkg{CasADi} does not expose them.}
\label{tab:compare}
\end{table}

We do \emph{not} claim the fastest solve. \pkg{qpOASES} and a warm-started active-set
grid are faster on small problems (Sections~\ref{sec:qpoases} and~\ref{sec:clarabel}).
Large dense problems admit faster incremental factorizations
(Section~\ref{sec:baseline}). Where every asset becomes free, a parallel interior-point
grid of $100$ approximate portfolios is faster too (Section~\ref{sec:clarabel}). What we
claim is an exact and complete frontier for less than a serial interior-point grid of
$100$ approximate portfolios, and for far less than a grid as fine as the frontier
itself (Section~\ref{sec:clarabel}).

The package \citep{cvxcla}\footnote{\href{\pypiurl}{\texttt{pypi.org/project/cvxcla}}}
implements the algorithm as described here, in the same notation.

Sections~\ref{sec:problem}--\ref{sec:iteration} describe the algorithm and what is proved
about it. Section~\ref{sec:operators} covers the operator interface,
Section~\ref{sec:usage} the package in use, Section~\ref{sec:experiment} the experiments
and Section~\ref{sec:conclusion} the limitations. Appendices~\ref{sec:proof}
and~\ref{sec:liftproof} prove Propositions~\ref{prop:termination} and~\ref{prop:lift},
and the supplementary material holds the full robustness studies and the comparison with
other open CLAs.

\section{Problem formulation}
\label{sec:problem}

Let $w\in\R^n$ be the portfolio weights, $\mu\in\R^n$ the expected returns,
$\Sig\in\R^{n\times n}$ the (symmetric, positive semidefinite) covariance,
$A\in\R^{m\times n}$, $b\in\R^m$ the equality constraints, $G\in\R^{p\times n}$,
$h\in\R^p$ the inequality constraints, and $\lb,\ub$ the bounds. The data $\mu$,
$\Sig$, $A$, $b$, $G$, $h$ must be finite. A bound may be infinite. The first turning
point is then found by the linear program of Section~\ref{sec:first}, which refuses a
problem whose expected return is unbounded. The
implementation traces the frontier through the \emph{return-parametrized} quadratic
program
\begin{equation}
\label{eq:qp}
\min_{w\in\R^n}\; \tfrac12\, w\trans \Sig\, w - \lambda\,\mu\trans w
\quad\text{subject to}\quad A w = b,\;\; G w \le h,\;\; \lb \le w \le \ub,
\end{equation}
where $\lambda \ge 0$ weights expected return against variance. It multiplies the
return, not the risk, so it is the reciprocal of the usual risk-aversion parameter:
large $\lambda$ means a risk-tolerant investor. The canonical instance
has the single budget row $\mathbf{1}\trans w = 1$; general $A$ and $G$ (group or sector
caps, a $\ge$ row negated) are handled in Section~\ref{sec:first} and Section~\ref{sec:ineq}. As $\lambda$ decreases from $+\infty$ to $0$, the optimiser moves from the
maximum-return portfolio to the global minimum-variance portfolio, and its locus is the
efficient frontier (Figure~\ref{fig:frontier}).

\paragraph{Optimality conditions.}
At fixed $\lambda$ the program is convex, so the KKT conditions are necessary and
sufficient. Partition the assets into a \emph{free} set $\F$ (weights not held at a
bound, generically strictly inside it) and a \emph{blocked} set $\B = \F^{c}$ (weights at $\lb_i$ or $\ub_i$),
and let $\Sset \subseteq \{1,\dots,p\}$ index the \emph{active} inequality rows. For
the free assets
\begin{equation}
\label{eq:kkt}
\begin{aligned}
\Sig_{\F\F}\, w_\F + \Sig_{\F\B}\, w_\B + A_\F\trans \nu + G_{\Sset\F}\trans \eta
  &= \lambda\, \mu_\F,\\
A_\F\, w_\F + A_\B\, w_\B &= b, \qquad
G_{\Sset\F}\, w_\F + G_{\Sset\B}\, w_\B = h_{\Sset},
\end{aligned}
\end{equation}
with multipliers $\nu\in\R^m$ and $\eta\in\R^{|\Sset|}_{\ge 0}$. The blocked weights
are known, so \eqref{eq:kkt} is linear in $(w_\F,\nu,\eta)$, and an active inequality
row enters exactly as an equality row: stacking $C = [\,A;\,G_{\Sset}\,]$ recovers the
equality-only form.

\paragraph{The affine segment.}
While the partition is fixed, the system matrix is constant and the right-hand side
affine in $\lambda$, so
\begin{equation}
\label{eq:segment}
w(\lambda) = \alpha + \lambda\,\beta,
\end{equation}
with $\alpha,\beta$ constant on the segment ($\beta_\B = 0$, $\alpha_\B = w_\B$); the
code calls them \code{r\_alpha} and \code{r\_beta}. This is the \emph{critical line}.
A \emph{turning point} is a value of $\lambda$ at which the partition must change, together with the portfolio there.

\section{The first turning point}
\label{sec:first}

At $\lambda = +\infty$ variance is irrelevant and \eqref{eq:qp} reduces to earning the
most expected return the constraints allow. For a single all-ones budget row
$\mathbf{1}\trans w = b$, the code uses Markowitz's greedy fill: from $\lb$, the
assets in descending order of $\mu$ are raised towards $\ub$ until the budget is met, to
within $10^{-12}$ so that round-off cannot skip the asset that should end inside its box.
The last asset touched is the single \emph{free} asset; all others are blocked. The same fill serves a budget
above one ($b > 1$) and dollar-neutral books ($b = 0$, negative $\lb$); ``leverage'' in
the interface means the gross-exposure cap of Section~\ref{sec:leverage}. The last asset is marked
free even when it lands exactly on a bound, so the reduced KKT system is non-singular
from the outset.

For a general equality system (weighted rows, or $m > 1$ rows such as sector or factor
neutrality), any $G$ or any infinite bound, the maximum-return vertex is the linear program
$\max_w \mu\trans w$ subject to the constraints, which \pkg{cvxcla} solves with the
dual simplex of \pkg{HiGHS} through its Python interface \pkg{highspy}; the free set is read off as the
assets strictly inside their bounds. Only this first step differs; the loop that
follows is written for a general $A$ throughout.

\paragraph{Tied maximum returns.}
The maximum-return set need not be a single vertex. When two or more assets share the
largest expected return, say because they were given the same forecast, the linear
program has a whole face of optima, and the greedy fill or the simplex returns one of
its vertices. The frontier does not start at an arbitrary one. As $\lambda \to +\infty$
the optimiser of \eqref{eq:qp} tends to the point of that face where the quadratic term
$\tfrac12 w\trans\Sig w$ is smallest, and the path leaves from there.
\pkg{cvxcla} starts at that point. It finds it with a second trace, run on the face
itself (the constraints plus the row $\mu\trans w = \mu\trans w_0$, with $w_0$ the
vertex the solver returned): that trace
minimizes the variance over the face at its own $\lambda = 0$, and its own start is made
unique by a generic linear term drawn from a fixed seed, so the result is deterministic.
Where $\Sig$ fails the conditioning test of the singularity guard, it is first shifted
by a multiple of $\mu\mu\trans$, which changes the objective on the face by a constant
only and removes a singularity along directions that change the return. The free set is
the assets strictly inside their bounds at the point found. The vertex the solver
returns is in general not that point, and a walk started there does not lie on the path:
on the tied problems of Section~\ref{sec:degeneracy} it is declined with an error.

The vertex itself can be degenerate, with every weight on a bound or a duplicated tight
row. Its partition is then read from a vertex of the linear program's optimal dual set,
which keeps it dual feasible, makes active an independent subset of the tight rows,
and starts the first segment at the vertex itself (Section~S6.3 of the supplementary material). Redundant equality rows, a repeated budget say, are
dropped before the trace starts; a vertex is refused as degenerate (Section~\ref{sec:errors}) only when its optimal dual set has no vertex.

\section{The turning-point iteration}
\label{sec:iteration}

From the first turning point the algorithm repeatedly (i) solves the reduced KKT system
for the affine segment \eqref{eq:segment}; (ii) finds the largest $\lambda$ below the
current one at which an \emph{event} occurs; (iii) flips the status of the single
coordinate responsible; and (iv) records the new turning point, stopping at
$\lambda = 0$.

\subsection{Solving the reduced KKT system by block elimination}
\label{sec:blockelim}

Write $C_\F$ for the active constraint rows restricted to the free set ($A_\F$ when
$\Sset = \varnothing$; Section~\ref{sec:ineq}), $d$ for their right-hand side and
$n_\F = |\F|$. The reduced system is the saddle-point problem
\begin{equation}
\label{eq:saddle}
\begin{bmatrix} \Sig_{\F\F} & C_\F\trans \\[2pt] C_\F & 0 \end{bmatrix}
\begin{bmatrix} w_\F \\ \nu \end{bmatrix}
=
\begin{bmatrix} r_1 \\ r_2 \end{bmatrix},
\end{equation}
solved for two right-hand sides at once: the ``$\alpha$ system'' with
$r_1 = -\Sig_{\F\B} w_\B$, $r_2 = d - C_\B w_\B$, and the ``$\beta$ system'' with
$r_1 = \mu_\F$, $r_2 = 0$. As is standard, the code eliminates the free block rather than
factor the saddle matrix: one multi-column solve against $\Sig_{\F\F}$ gives
$Y = \Sig_{\F\F}\inv C_\F\trans$ and $z = \Sig_{\F\F}\inv r_1$, the multipliers
$\nu^{\alpha}$, $\nu^{\beta}$ solve the small Schur system $S\nu = C_\F z - r_2$ with
$S = C_\F Y$ of order $m_c = m + |\Sset|$, and $w_\F = z - Y\nu$ gives $\alpha_\F$ and
$\beta_\F$. The solve against $\Sig_{\F\F}$ dominates; for the plain budget
$S$ is a scalar.

\paragraph{Nearly dependent rows.}
With $1 < m_c \le n_\F$ the rows are first replaced by an orthonormal basis of
their span, $C_\F\trans = QR$, and the system is solved with $Q$ in place of
$C_\F\trans$, the target $R^{-\top} r_2$, and the multipliers recovered by a
triangular solve with $R$. The condition number of $C_\F \Sig_{\F\F}\inv C_\F\trans$ can reach
$\operatorname{cond}(\Sig_{\F\F})\operatorname{cond}(C_\F)^2$, while
$Q\trans\Sig_{\F\F}\inv Q$ is no worse conditioned than $\Sig_{\F\F}$, so nearly
dependent active rows lose accuracy in proportion to $\operatorname{cond}(C_\F)$, the
sensitivity of the constraint data, and not to its square. Solving only for the free block keeps every step a solve of size
$n_\F$, where \citet{markowitz2021} assemble one large KKT system over all variables.

The reduced gradients $\gamma = \Sig\alpha + C\trans\nu^{\alpha}$ and
$\delta = \Sig\beta + C\trans\nu^{\beta} - \mu$ give the bound multiplier
$\gamma_i + \lambda\delta_i$ of each blocked asset along the segment; the products with
$\Sig$ go through the covariance operator of Section~\ref{sec:operators}.

\subsection{Event detection}
\label{sec:events}

The segment stays optimal until one of four events changes the active set. Markowitz's
two act on the box bounds: a free weight $\alpha_i + \lambda\beta_i$ reaches a bound, or
a blocked asset's multiplier $\gamma_i + \lambda\delta_i$ changes sign. The other two are
the same moves on the rows of $G w \le h$ (Section~\ref{sec:ineq}). The candidates form a matrix $L\in\R^{(n+p)\times 4}$, one row per
variable or inequality row, with $-\infty$ where an event cannot occur, under two
numerical guards:
\begin{itemize}
\item \textbf{Slope floor.} A slope at round-off level is treated as zero. The floor is
$\sqrt{\varepsilon_{\text{mach}}}$ in the problem's own units, so the trace is
invariant to rescaling $\mu$ or $\Sig$ (Section~S6.1).
\item \textbf{$\lambda$ window.} Candidates above the current $\lambda$, beyond a
relative $10^{-10}$, lie outside the segment and are discarded; the same window decides
which events are tied.
\end{itemize}
The next turning point is $\lambda^{\star} = \max_{i,t} L_{it}$; if
$\lambda^{\star} \le 0$ the walk has reached the minimum-variance portfolio, appends it
at $\lambda = 0$, and stops.

\subsection{General linear inequalities}
\label{sec:ineq}

A row of $G w \le h$ is the analogue of a box bound: either \emph{active}
($g_j\trans w = h_j$) or slack. While active it is carried through the reduced solve as
an extra equality row, stacked under $A$ into $C_\F = [\,A_\F;\,G_{\Sset\F}\,]$, so each
step is still one solve against $\Sig_{\F\F}$ (through the operator interface) feeding
an $(m+|\Sset|)$-dimensional Schur complement. The box bounds stay a separate per-variable
active set, so the box-only problem pays nothing for the generalization.

The stacked solve returns an affine multiplier
$\eta_j(\lambda) = \eta_j^{\alpha} + \lambda\,\eta_j^{\beta}$ for each active row, and
the two row events mirror the box events:
\begin{itemize}
\item \textbf{Activate.} An inactive row, whose residual
$s_j(\lambda) = g_j\trans w(\lambda) - h_j = (g_j\trans\alpha - h_j) + \lambda\,g_j\trans\beta$
is negative, binds at $\lambda_j = (h_j - g_j\trans\alpha)/(g_j\trans\beta)$, admissible
when $g_j\trans\beta < 0$ ($s_j$ rises to zero as $\lambda$ falls).
\item \textbf{Release.} An active row releases at
$\lambda_j = -\eta_j^{\alpha}/\eta_j^{\beta}$, where its multiplier reaches zero,
admissible when $\eta_j^{\beta} > 0$.
\end{itemize}
These two events fill their own columns of the trailing $p$ rows of $L$, one row per
inequality, so a group cap or factor-exposure band can bind and release anywhere along
the frontier (Section~\ref{sec:exactness}). With $m_c = m + |\Sset|$ stacked rows, a
step costs one solve against $\Sig_{\F\F}$ with $m_c + 2$ right-hand sides,
$O(n_\F^3 + n_\F^2 m_c)$ on the dense backend and $O(n_\F K (K + m_c) + K^3)$ on the
factor one. It also costs $O(n_\F m_c^2 + m_c^3)$ for the Schur complement and the
independence test of the rows, $O(n + pn)$ for the event scan, and the products with
$\Sig$ behind the reduced gradients, $O(n^2)$ on the dense backend and $O(nK)$ on the
factor one. With many active rows the terms in $m_c$ dominate
(Section~\ref{sec:degeneracy}). A row that is tight but a combination of the active rows on the
free set is supported: at the first vertex only an independent subset of the tight rows
is made active (Section~\ref{sec:first}), and during the trace such a row has zero slope,
$g_j\trans\beta = 0$ (since $C_\F\beta_\F = 0$), so its activation event does not fire.
The active rows themselves must stay linearly independent on the free set, or the Schur
complement is singular, as when several caps bind at once in the same direction. Before
each solve the rows are tested, and a dependent set is refused as degenerate at that $\lambda$.

\subsection{Anti-cycling and termination}
\label{sec:bland}

On degenerate problems (tied returns, exchangeable assets, several constraints active at
once) several events can share $\lambda^{\star}$, and a naive rule can cycle. Among all
events within tolerance of $\lambda^{\star}$ the implementation picks the lowest
coordinate index, and within it the lowest event column, and flips that coordinate
alone; under a gross-exposure cap the cap's own events come first
(Section~\ref{sec:leverage}). Call a partition (free set, blocked bounds, active rows $\Sset$) \emph{valid} at
$\lambda$ when its segment respects the bounds and the inactive rows there and its
multipliers have the right signs.

\begin{proposition}\label{prop:termination}
Let $\Sig \succ 0$. Consider the walk in exact arithmetic with every threshold zero (the
tie window, the slope floors and the bound tolerance) and no iteration cap, started from
a partition valid for all sufficiently large $\lambda$. Suppose that wherever it changes
partition, steps of zero length included, the constraints holding with equality (the
rows of $A$, the rows of $G$ with $g_j\trans w = h_j$, and the bounds on which a weight
sits) have linearly independent gradients, those with a zero multiplier included. Then the walk never returns to a partition it has left, and it reaches
$\lambda = 0$ after finitely many turning points.
\end{proposition}

\begin{proof}[Outline]
Every condition of a partition is affine in $\lambda$, so a partition left at a turning
point is invalid at every smaller $\lambda$ and can recur only within a tie. At a tie the
slope of the next segment solves a strictly convex QP with a positive-definite
complementarity matrix, and the lowest-index flip is Murty's least-index pivot on it,
which is finite (Appendix~\ref{sec:proof}).
\end{proof}

\paragraph{Relation to earlier work.}
The ingredients are classical: the CLA is parametric principal pivoting on a linear
complementarity problem \citep{cottle2010}; least-index rules make pivoting methods for
quadratic programming finite on degenerate problems \citep{chang1980}, also in an
active-set method \citep[Appendix]{gould1991}; and Murty's rule is finite on a
complementarity problem with a P-matrix \citep{murty1974, cottle2009}. Parametric methods
mostly assume every critical value nondegenerate \citep{arseneau1999}, as
\citet[Section~5]{gould1991} does; \citet{ritter1981} shows how to relax that
assumption, and \citet{arseneau1999} solve the direction problem at a degenerate
critical value as a separate quadratic program. We claim no priority for resolving such
values by least-index pivoting inside a parametric method. What
Proposition~\ref{prop:termination} contributes is a proof for the CLA as specified here
and implemented in \pkg{cvxcla}: the correspondence of Table~\ref{tab:pivots} between its
own event types and the complementary pairs of the direction problem makes its ordinary
lowest-index flip Murty's rule, with general rows $Gw \le h$, so a tie needs neither an
auxiliary solve nor a modified pivot.

\paragraph{Scope.}
This is not an anti-cycling rule for degenerate parametric QPs in general. It needs the
parameter in the linear term only, so that every condition is affine in $\lambda$, and a
direction problem at a tie whose complementarity matrix is a P-matrix, the class on which
the least-index rule is finite. An event-based walk on any parametric QP with both
features inherits the result; the lift of Section~\ref{sec:leverage}, whose Hessian is
only positive semidefinite, lacks the second.

\subsection{Gross-exposure caps}
\label{sec:leverage}

A cap $\lVert w\rVert_1 \le c$ on gross exposure (under a full budget, $c = 1.3$ is a
130/30 book) is polyhedral but not a single row of $G$. The code lifts it, as
\citet{jacobs2005} lift long--short problems under the Regulation~T margin constraint,
the same cap with $c = 2$. Each asset
whose box straddles zero is split into a long and a short leg, $w_i = x_i^+ - x_i^-$
with $x_i^+\in[0,\ub_i]$ and $x_i^-\in[0,-\lb_i]$; a long-only or short-only asset keeps one
leg, so a long-only problem is not enlarged. With $w = Px$ for the signed
leg-to-asset map, the cap becomes the one row $\mathbf{1}\trans x \le c$ appended to
$GP$, the other constraints carry over as $AP$ and $GP$, and the mean becomes
$P\trans\mu$. The lifted program is an instance of \eqref{eq:qp} with the same
$\lambda$, traced by the loop above and mapped back through $P$ (validated in
Section~\ref{sec:exactness}).

The lifted covariance $P\trans\Sig P$ is singular, since raising both legs of one
asset leaves $w$ unchanged. The loop never meets that singularity. Call a leg
\emph{idle} when the other leg of its asset is off its lower bound; the event search
drops the leave-a-bound events of idle legs, so both legs of an asset are never free
together. Every free block is then a signed principal submatrix of $\Sig$, served
through the operator interface without forming $P\trans\Sig P$, and a factor backend
keeps its Woodbury solve.

One identity carries the analysis of the lift. Let $\phi$ be the gradient of the Lagrangian
in $w$ without the cap and the box, and $\zeta \ge 0$ the cap's multiplier ($\zeta = 0$
while the cap is slack). The multiplier of a leg's lower bound, its reduced gradient, is
$r_{i^+} = \phi_i + \zeta$ for the long leg of asset $i$ and $r_{i^-} = -\phi_i + \zeta$ for
the short one, so
\begin{equation}\label{eq:legsum}
r_{i^+} + r_{i^-} = 2\zeta.
\end{equation}
Three consequences follow. A dropped event never fires alone: an idle leg's multiplier is
$2\zeta + \pi$, with $\pi \ge 0$ the multiplier of the other leg's upper bound, so it
reaches zero only where $\zeta$ or $\pi$ does, and the cap or the other leg then releases
at the same $\lambda$. Ties come in groups: when the cap releases, $\zeta$ reaches zero,
and both legs of every asset held at zero have zero multipliers at once. And where the cap
binds with $\zeta > 0$, every asset held at zero has a leg whose multiplier is positive,
so no direction of the next segment can raise both its legs, and the direction problem
at a tie keeps the strict convexity that Proposition~\ref{prop:termination} needs. At a
tie the cap's own events, its release or activation, are taken before the lowest-index
rule applies. Dropping the idle legs' events loses nothing, and where the cap binds with
a positive multiplier the walk leaves every tie:

\begin{proposition}\label{prop:lift}
Let $\Sig \succ 0$. Start the walk on the lifted problem from a valid partition in which
no asset has both legs off zero, and suppose that the active rows stay linearly
independent on the free legs, which the code checks (Section~\ref{sec:ineq}). Then, in
exact arithmetic,
(i) no asset ever has both legs off their lower bound, so every free block is positive
definite;
(ii) whenever a dropped event would fire, an event that is not dropped fires at the same
$\lambda$; and, if the walk leaves every tie after finitely many steps,
(iii) every segment of positive length is optimal for the lifted problem, its image under
$P$ is the frontier of \eqref{eq:qp} under the cap, and every turning point of that
frontier is a turning point of the trace; and
(iv) the walk reaches $\lambda = 0$ after finitely many turning points. Moreover,
(v) at a tie at which the cap holds with a positive multiplier, if the gradients of the
lifted constraints holding with equality there (the rows of $AP$, the active rows of
$GP$, the cap row and the leg bounds on which a leg sits) are linearly independent, the
walk leaves the tie after finitely many steps.
\end{proposition}

Appendix~\ref{sec:liftproof} gives the proof, which rests on \eqref{eq:legsum}: its
first consequence gives (ii) and its third gives (v). Parts (iii) and (iv) assume that
the walk leaves every tie after finitely many steps; (v) proves this where the cap binds
with a positive multiplier. Where the cap is slack or binds with a zero multiplier it is
open, and the iteration cap covers it (Table~\ref{tab:coverage}); on the long-short
stress families of Section~\ref{sec:degeneracy} the walk leaves every such tie.
Section~S6.2
treats two edge cases of the first vertex.

\subsection{What is proved, and the safeguards}
\label{sec:degeneracy}

Propositions~\ref{prop:termination} and~\ref{prop:lift} cover the walk in exact
arithmetic under their hypotheses. This section says what holds outside them, how the
code guards the walk in floating point, and what the stress tests find.

\paragraph{Beyond the hypotheses.}
Table~\ref{tab:coverage} sorts the features of the package by what is proved for them.
Two weaker statements hold more widely. Because $\Sig \succ 0$, $w(\lambda)$ is unique
and affine wherever one set of active constraints is optimal. The frontier therefore has
finitely many turning points whether or not the constraints are independent. And every
trace stops. The walk records the partitions it visits at each $\lambda$ and stops at
the first one it visits twice, and an iteration cap of $100(n+p+1)$, a hundred times a
walk in which every coordinate changes status once, bounds every other walk (under the
lift $n$ counts the legs and $p$ includes the cap row). Either error refuses the trace
instead of returning a partial frontier. The iteration cap is a safeguard and not a
bound, since
the number of turning points can grow exponentially with $n$ (Section~\ref{sec:scaling}).
No trace in this paper uses more than $1.5\%$ of it. Outside the hypotheses the argument
of Appendix~\ref{sec:proof} does not apply, so we prove neither that the walk leaves
every tie nor that a partition it has left never recurs.

\begin{table}[t]
\centering
\small
\renewcommand{\arraystretch}{1.2}
\newcolumntype{L}[1]{>{\raggedright\arraybackslash}p{#1}}
\begin{tabular}{@{}L{0.33\textwidth}L{0.35\textwidth}L{0.25\textwidth}@{}}
\toprule
Feature & Outside the hypotheses because & What holds \\
\midrule
Box bounds, $Aw = b$, $Gw \le h$, $\Sig \succ 0$ & -- (if the active constraints are
independent at every turning point) & Proposition~\ref{prop:termination} \\
Degenerate or tied maximum-return start (Section~\ref{sec:first}) & only the start:
dependent active constraints, or a face of optima & Proposition~\ref{prop:termination}
for the walk after the start, if its hypotheses hold there \\
Dependent constraints at a later tie & $M$ of Appendix~\ref{sec:proof} only positive
semidefinite & finite frontier; iteration cap \\
Singular $\Sig$, solved on the null space (Section~\ref{sec:degeneracy}) & $\Sig \not\succ 0$ & iteration cap \\
Gross-exposure cap (Section~\ref{sec:leverage}) & the lifted covariance is singular & Proposition~\ref{prop:lift}: no turning point lost if every tie is left; finite at ties
where the cap binds with a positive multiplier; iteration cap at the other ties \\
\bottomrule
\end{tabular}
\caption{What is proved for each feature. The start, the first turning point at
$\lambda = \infty$, lies outside Proposition~\ref{prop:termination}, which covers the walk
that follows it. ``Finite frontier'' is the finite number of turning points; ``iteration
cap'' stands for the iteration cap and the check for a revisited partition, which stop a
trace with an error rather than a partial frontier. A partition with dependent active rows is refused
(Section~\ref{sec:ineq}).}
\label{tab:coverage}
\end{table}

\paragraph{In floating point.}
The code runs this walk with positive thresholds, and it agrees with the walk of
Proposition~\ref{prop:termination} only where every margin exceeds them. The tie window
and the slope floor are meant to make the computed signs agree with the exact ones; that
is not proved either. One case where the thresholds mattered is fixed in release 3.1.3:
a box narrower than the tolerance that places a weight on a bound ($10^{-5}$ by default),
on which an earlier release could hold a weight on the wrong bound and stop with an
error, is now traced, the weight going to the nearer bound. As a further safeguard,
every turning point is checked against the
bounds, $A w = b$ and $G w \le h$ before it is accepted, and every trace ends with the
KKT certificate of Section~\ref{sec:exactness} at the start and at the midpoint of each segment; a trace
that fails it is refused.

Sections~S1--S4 of the supplementary material give the details and the full results of
the studies summarized below.

\paragraph{Round-off.}
A turning point that round-off has left a hair outside its box is projected back onto the
feasible set before it is validated. Measured on the rank-deficiency sweep below and on
ten windows of the S\&P~500 (\target{validate-projection}), the projection moves a weight
by round-off only.

\paragraph{Rank deficiency.}
A singular free block $\Sig_{\F\F}$ need not make the reduced system \eqref{eq:kkt}
singular: it is uniquely solvable when $Z\trans\Sig_{\F\F}Z$ is positive definite, where
the columns of $Z$ span $\{v : C_\F v = 0\}$. A guard asks the backend for the reciprocal
condition number of $\Sig_{\F\F}$, or a lower bound on it, without forming a block the
backend does not hold. Below $10^{-12}$ it forms $Z\trans\Sig_{\F\F}Z$ through
\code{block\_matvec}, solves the segment on that null space, and declines the trace with a
diagnosis only when that block is singular too. This is the one step at which the factor
backend forms a matrix the size of the free set; on the timed factor markets of
Section~\ref{sec:scaling} its bound is $5\times10^{-7}$ or more, so it is not reached.

\paragraph{Stress tests.}
On sample covariances of $120$ assets from as few as $15$ observations every trace
completes and matches a reference QP (\target{degeneracy}); with a prescribed spectrum
every trace is certified up to $\textrm{cond}(\Sig) = 10^{16}$ when the eigenvectors are
random, and the guard declines a band just above $10^{12}$ when they are aligned with the
assets (\target{validate-conditioning}). On four tie-heavy families of $32$ instances
each (\target{tie-degeneracy}), $127$ of $128$ traces pass the KKT certificate of
Table~\ref{tab:kkt} and the other is declined; started at a wrong vertex of a tied face,
every trace is declined rather than returning a wrong frontier. On three long-short
families under the cap (\target{lift-ties}), $383$ of $384$ traces are certified and one
is declined, and the walk leaves all $8{,}017$ ties at which the cap is slack or binds on
one side only, where its multiplier is zero. No trace stops with a \code{CycleError}.
With many active rows a step costs more: about $34$ times a box-only step
at $n = 240$ with a median of $170$ active rows (\target{active-rows}).

\section{The covariance as an operator}
\label{sec:operators}

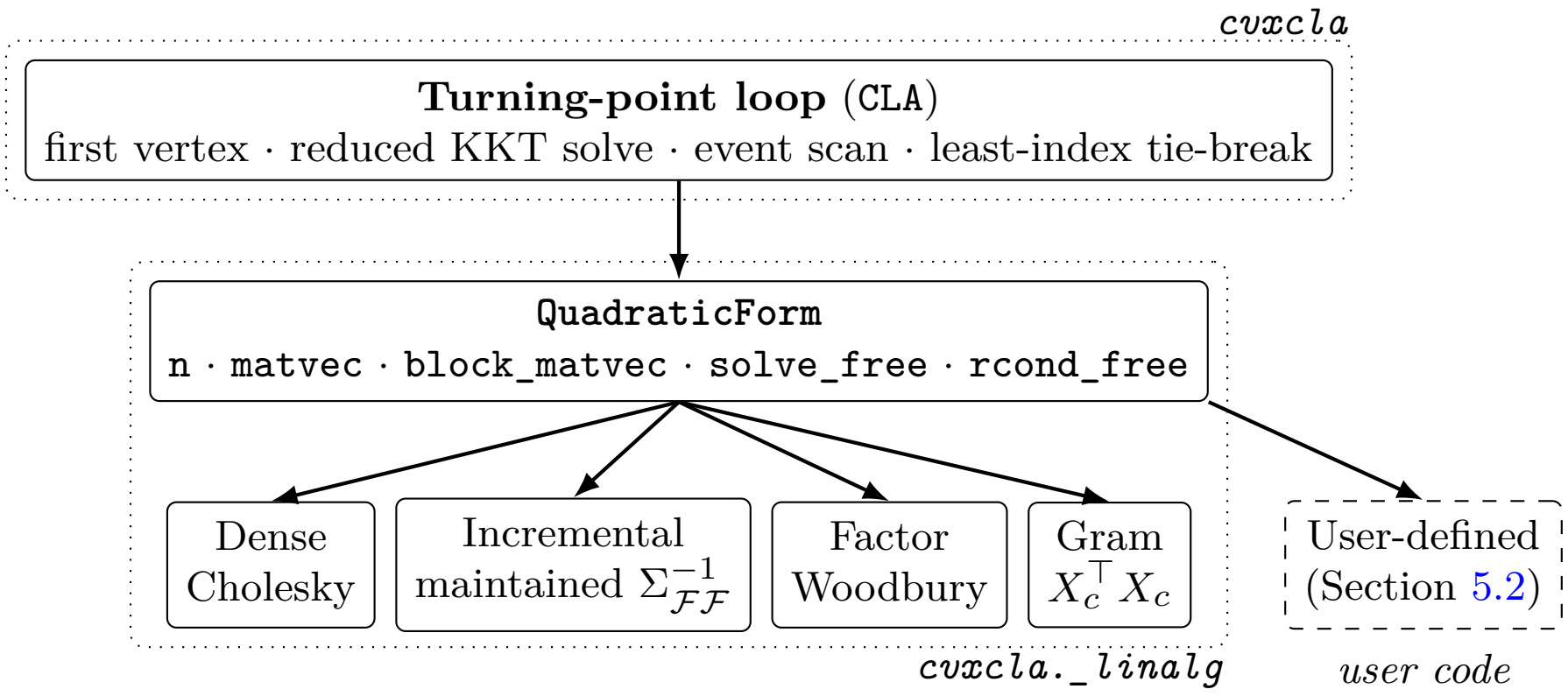
\begin{figure}[t]
\centering
\begin{tikzpicture}[
  box/.style={draw, rounded corners=2pt, align=center, font=\small, inner sep=4pt},
  pkg/.style={draw, dotted, rounded corners=3pt, inner sep=4pt},
  pkglabel/.style={font=\scriptsize\itshape, inner sep=1pt},
  arrow/.style={-{Latex[length=2mm]}, thick}]
\node[box] (dense) {Dense\\Cholesky};
\node[box, right=0.15cm of dense] (inc) {Incremental\\maintained $\Sig_{\F\F}\inv$};
\node[box, right=0.15cm of inc] (fac) {Factor\\Woodbury};
\node[box, right=0.15cm of fac] (gram) {Gram\\$X_c\trans X_c$};
\node[box, right=0.7cm of gram, dashed] (user) {User-defined\\(Section~\ref{sec:custom})};
\path (dense.west) -- (gram.east) coordinate[midway] (opmid);
\coordinate (optop) at (opmid |- dense.north);
\node[box, anchor=south] (proto) at ([yshift=0.75cm]optop) {\textbf{\code{QuadraticForm}}\\
  \code{n} $\cdot$ \code{matvec} $\cdot$ \code{block\_matvec} $\cdot$ \code{solve\_free} $\cdot$ \code{rcond\_free}};
\node[box, anchor=south] (loop) at ([yshift=0.75cm]proto.north) {\textbf{Turning-point loop} (\code{CLA})\\
  first vertex $\cdot$ reduced KKT solve $\cdot$ event scan $\cdot$ least-index tie-break};
\draw[arrow] (loop.south) -- (proto.north);
\foreach \b in {dense, inc, fac, gram} \draw[arrow] (proto.south) -- (\b.north);
\draw[arrow] (proto.south east) -- (user.north);
\node[pkg, fit=(loop)] (pkgcla) {};
\node[pkglabel, anchor=south east] at (pkgcla.north east) {\code{cvxcla}};
\node[pkg, fit=(proto) (dense) (gram)] (pkglinalg) {};
\node[pkglabel, anchor=north east] at (pkglinalg.south east) {\code{cvxcla.\_linalg}};
\node[pkglabel, anchor=north] at ([yshift=-4pt]user.south) {user code};
\end{tikzpicture}
\caption{The covariance enters the turning-point loop only through the
\code{QuadraticForm} protocol; the backends below it are interchangeable. Dotted boxes
mark the two layers of the package: the loop, and the linear-algebra layer
\code{cvxcla.\_linalg} with the protocol and the four built-in operators, which the
loop's layer builds from its inputs. A user-defined backend implements the protocol in the user's own code.}
\label{fig:design}
\end{figure}

The design separates the path-following algorithm from the storage and solution of the
quadratic form (Figure~\ref{fig:design}). The turning-point step itself needs only three
operations on the covariance: a matrix--vector product $\Sig x$, a multi-column solve
against the free block $\Sig_{\F\F}\inv R$, and the free-to-blocked cross product
$\Sig_{\F\B}\,x_\B$, which is formed from the first. A backend supplies them through the
protocol \code{QuadraticForm}, defined in the package's linear-algebra layer, whose
five members are listed in
Table~\ref{tab:protocol}; two of them serve the gross-exposure lift and the singularity
guard. The algorithm never assumes an explicit matrix, and it assumes of a backend only
that $\Sig$ is symmetric and that every free block it solves is positive definite on
the null space of the active rows, which \code{rcond\_free} lets it check before
trusting the solve (Section~\ref{sec:degeneracy}). Four backends ship with the package, and a user can add
others without touching the loop (Section~\ref{sec:custom}).

The protocol is therefore more than a matrix-free product. A generic linear operator,
such as SciPy's \code{LinearOperator}, supplies $\Sig x$ and nothing else. What the CLA
needs beyond it is the solve against $\Sig_{\F\F}$: a principal submatrix that changes
with the free set at every turning point, solved for all the columns of $R$ at once.
With a product alone, each such solve would be an inner iterative method, whose tolerance
would bound the exactness of the frontier, and the singularity guard would have no
condition estimate. The structures worth exploiting survive restriction to the free set.
A principal submatrix of a diagonal-plus-low-rank matrix is again diagonal plus low rank,
$\operatorname{diag}(d_\F) + U_\F\Delta U_\F\trans$ in the notation of \eqref{eq:factor}, and one of a block-diagonal matrix is
again block diagonal. So the protocol hands the solve, and the condition estimate beside
it, to the backend, which knows the structure and can solve directly.

The protocol, the four operators, the bordered solve of \eqref{eq:saddle} and the affine
projection of Section~\ref{sec:degeneracy} live in a private subpackage,
\code{cvxcla.\_linalg} (\srcfile{src/cvxcla/_linalg/}{src/cvxcla/\_linalg}), which knows
nothing of portfolios; the rest of \pkg{cvxcla} holds what is specific to the frontier:
the loop, the first vertex, the event scan, the lift and the checks.

\begin{table}[t]
\centering
\small
\begin{tabular}{p{0.32\textwidth}p{0.29\textwidth}p{0.28\textwidth}}
\hline
Member & Returns & Used for \\
\hline
\code{n} & the number of assets & sizes \\
\code{matvec(x)} & $\Sig x$, for a vector or a matrix $x$ & gradients, the cross product \\
\code{block\_matvec(rows, cols, v)} & $\Sig_{\text{rows},\text{cols}}\, v$ & the gross-exposure lift (Section~\ref{sec:leverage}) \\
\code{solve\_free(free, R)} & $\Sig_{\F\F}\inv R$ & the reduced KKT solve (Section~\ref{sec:blockelim}) \\
\code{rcond\_free(free)} & the reciprocal condition number of $\Sig_{\F\F}$, or a lower bound & the singularity guard \\
\hline
\end{tabular}
\caption{The \code{QuadraticForm} protocol. Index sets are integer arrays into $\{0,\dots,n-1\}$.}
\label{tab:protocol}
\end{table}

\paragraph{Dense.} \code{DenseCovariance} wraps an explicit matrix and solves the free
block by Cholesky, falling back to LU on the rare block that is not numerically
positive definite. It reproduces the classical CLA and is
the reference backend.

\paragraph{Incremental dense.}
\label{sec:incremental}
\code{IncrementalDenseCovariance} traces the same turning points but \emph{maintains}
$\Sig_{\F\F}\inv$: because the free set changes by one asset per turning point, a
bordered rank-one update or a symmetric deletion costs $O(n_\F^2)$ against a fresh
$O(n_\F^3)$ factorization. A non-positive Schur pivot or a multi-asset change triggers a
full refactorization. A maintained inverse carries round-off from step to step over the
roughly $n$ updates of a trace, so the backend is opt-in; Section~\ref{sec:baseline}
measures its gain and its drift.

\paragraph{Factor (diagonal-plus-low-rank).}
\code{FactorCovariance} represents
\begin{equation}
\label{eq:factor}
\Sig = \operatorname{diag}(d) + U\,\Delta\,U\trans,
\qquad d\in\R^{n}_{>0},\; U\in\R^{n\times K},\; \Delta\in\R^{K\times K},
\end{equation}
the form of factor models \citep{sharpe1963} and of eigenvalue-clipped covariances. The
free-block solve never forms $\Sig_{\F\F}$; it uses the Woodbury identity
\begin{equation}
\label{eq:woodbury}
\Sig_{\F\F}\inv = D_\F\inv - D_\F\inv U_\F\, W\inv\, U_\F\trans D_\F\inv,
\qquad
W = \Delta\inv + U_\F\trans D_\F\inv U_\F \in\R^{K\times K},
\end{equation}
so a solve costs $O(n_\F K^2 + K^3)$ rather than $O(n_\F^3)$, storage is $O(nK)$, and
the cross product is $U_\F\,\Delta\,(U_\B\trans x_\B)$.

The admissible model is $d > 0$ and $\Delta$ symmetric positive semidefinite.
\code{FactorCovariance} folds $\Delta$ into the loadings when it is built: with
$\Delta = V\Lambda V\trans$ it stores $U' = U V_+ \Lambda_+^{1/2}$, the directions of
positive variance, and an identity inner matrix, which is the same $\Sig$. The
Woodbury solve \eqref{eq:woodbury} then runs with $U'$ and $W = I + U_\F'^{\top}
D_\F\inv U_\F'$ and never inverts $\Delta$. A singular factor covariance, from a factor
with zero variance or perfectly correlated factors, is therefore admissible, and its rank
$K$ is the number of directions kept. An indefinite $\Delta$ is refused: a signed
low-rank term can still give a positive-definite $\Sig$, but $W$ would then be
indefinite, so such a covariance is passed as a dense matrix. Since $d > 0$, $W$ is
positive definite, and the factor solve needs no guard of its own beyond the one on
$\Sig_{\F\F}$. Section~\ref{sec:exactness} checks the backend on ill-conditioned models. A
low-rank \emph{approximation} of a sample covariance traces the frontier of the
approximation, a different frontier (Section~\ref{sec:empirical}).

\paragraph{Data matrix (Gram).}
\label{sec:gram}
A sample covariance is a Gram matrix: for the column-centred returns
$X_c\in\R^{T\times n}$, $\Sig = X_c\trans X_c/(T-1)$. \code{GramCovariance} implements
the protocol straight from $X_c$ in $O(Tn)$ storage; \citet{jacobs2005} note a fast CLA
for historical covariances with more securities than periods. When $T<n$ the matrix is singular,
and once the free set outgrows the data rank the free block is singular too; the active
rows still hold it on their null space, where it is solved (Section~\ref{sec:degeneracy});
Proposition~\ref{prop:termination} assumes $\Sig \succ 0$, so for such a trace only the
iteration cap guarantees termination (Table~\ref{tab:coverage}).
An optional ridge $\theta I$ (the argument \code{ridge}) makes $\Sig$ positive definite,
which gives a different, regularized frontier. With a ridge and $T < n_\F$ the solve is a
Woodbury solve in the $T$-dimensional observation space, $O(n_\F T^2 + T^3)$ per step
instead of $O(n_\F^3)$; without one the backend forms the free block,
$O(T n_\F^2 + n_\F^3)$. The backend is the right choice in two cases. One is an $n$ too
large for an $n\times n$ matrix to be stored, since it holds only $Tn$ numbers. The other
is a ridge with few observations relative to the assets ($T \ll n$) and many assets
free. Otherwise the dense matrix is as fast or faster (Section~\ref{sec:empirical}).

\subsection{Regularization through the operator}
\label{sec:regularization}

A quadratic penalty $\tfrac{\theta}{2}\, w\trans M w$, with $M \succeq 0$ independent of
$\lambda$, keeps the path piecewise linear and is the substitution
$\Sig \mapsto \Sig + \theta M$, a ridge ($M = I$) or a factor-exposure penalty
($M = B B\trans$), supplied as the covariance; \code{GramCovariance} with $\theta>0$ and
\code{FactorCovariance} already are such forms. A rank-deficient sample covariance needs
neither as long as the active rows keep the free block positive definite on their null
space (Section~\ref{sec:degeneracy}).

\subsection{Writing a backend}
\label{sec:custom}

A backend is a subclass of \code{QuadraticForm} that implements the five members of
Table~\ref{tab:protocol}. For a block-diagonal covariance $\Sig = \operatorname{blockdiag}(S_1, \dots, S_q)$,
assets in groups with no cross-group covariance (a structure the package does not
ship), \code{solve\_free} splits into one Cholesky solve per block and \code{rcond\_free}
reads the condition number from the eigenvalues of the free parts of the blocks; the complete class is in the package documentation
(\srcfile{docs/custom-backend.md}{docs/custom-backend.md}) and, runnable, in the
replication materials (\replfile{replication/custom_backend.py}{custom\_backend.py}).
A sparse matrix with a sparse Cholesky factor, a Kronecker product, or a matrix-free
operator with an iterative \code{solve\_free} fit the same five members. The frontier is
exact to the accuracy of \code{solve\_free}; an approximate solver traces the frontier of
the matrix it effectively applies.

On four groups of five assets the block-diagonal backend traces the same $19$ turning
points as the dense matrix. A
trace is checked at run time against the backend it was given; whether that backend
applies the intended $\Sig$ is what the KKT certificate of Section~\ref{sec:exactness}
tests when given the explicit matrix, shipped as \code{cvxcla.certify}.

\section{The package in use}
\label{sec:usage}

The package \citep{cvxcla} exposes the algorithm as one class, \code{CLA}, whose
constructor takes $\mu$, the covariance (an array or any backend of
Section~\ref{sec:operators}), the bounds and the constraints, and traces the whole
frontier, so every object holds a complete, validated frontier; a changed $\mu$ or $\Sig$
needs a new trace. The result is the list of turning points, each with its weights,
$\lambda$, free set and active rows. The maximum-return vertex appears twice, at
$\lambda = \infty$ and at the first finite turning point, so that consecutive turning
points bound one segment; counts of turning points in this paper include it twice.
Because the frontier is piecewise linear in $w$, a portfolio between two turning points is
their convex combination, so the frontier can be filled in with no discretization error.

\paragraph{The maximum-Sharpe portfolio.}
\label{sec:frontier}
The same structure makes the maximum of the Sharpe ratio $\mu\trans w/\sqrt{w\trans\Sig w}$
over the frontier exact. The ratio reads $\mu$ as excess returns, a risk-free rate of zero;
a rate $r_f$ is applied by passing $\mu - r_f\mathbf{1}$, which under a full budget lowers
$\mu\trans w$ by the constant $r_f$ and leaves the turning points unchanged. On a segment $w(t) = (1-t)\,w_0 + t\,w_1$, $t \in [0,1]$, the
return is affine and the variance quadratic in $t$, so the ratio $S(t)$ has at most one
stationary point,
\begin{equation}\label{eq:tstar}
t^\star = \frac{a_0 c_1 - 2 a_1 c_0}{a_1 c_1 - 2 a_0 c_2},
\end{equation}
with $a_0 = \mu\trans w_0$, $a_1 = \mu\trans(w_1 - w_0)$ and $c_0 + c_1 t + c_2 t^2$ the
variance along the segment. Comparing $S(0)$, $S(1)$ and, when $0 < t^\star < 1$,
$S(t^\star)$ on every segment gives the maximum over the computed frontier without
assuming the ratio is unimodal, at the cost of one product with $\Sig$ per segment.
The ratio is defined only where the variance is positive. Points of zero variance, such as
$w = 0$ at the end of a dollar-neutral frontier or a portfolio in the null space of a
singular $\Sig$, are skipped. A frontier with no point of positive variance raises an
error, and a maximum that is not positive, where no frontier portfolio has a positive
expected return, is returned with a warning.

\paragraph{Inputs outside the domain.}
\label{sec:errors}
Redundant rows, tied maximum returns, and a singular $\Sig$ that the active rows keep
positive definite on the free block, such as a sample covariance from fewer observations
than assets (Section~\ref{sec:gram}), are traced. Every other input outside the
algorithm's domain stops with an error that names the cause, never with a partial or
unchecked frontier: constraints with no feasible point before the walk starts; a
degeneracy the walk cannot resolve, a dual set without a vertex at the start
(Section~\ref{sec:first}) or a free block singular even on the null space of the active
rows, where it occurs; and a failed validation, revisited partition, iteration cap or
closing certificate at the end (Section~\ref{sec:degeneracy}). Each case is a test of the
package.

\subsection{A worked example: a 130/30 book}
\label{sec:worked}

On the S\&P 500 snapshot of Section~\ref{sec:data}, $494$ stocks over $1213$ days,
with annualized moments, the book is fully invested, holds at most $5\%$ and is short at
most $3\%$ of any stock, holds at most $6\%$ in total in ten large technology names, and caps
gross exposure at $130\%$, which \pkg{cvxcla} lifts (Section~\ref{sec:leverage}). With
the returns loaded (\replfile{listings/worked_data.py}{worked\_data.py}), a builder states
the problem term by term and traces it:

\begin{codeblock}
\codefile{worked_book}
\outputfile{worked_book}
\end{codeblock}

\begin{figure}[t]
\centering
\includegraphics[width=0.6\textwidth]{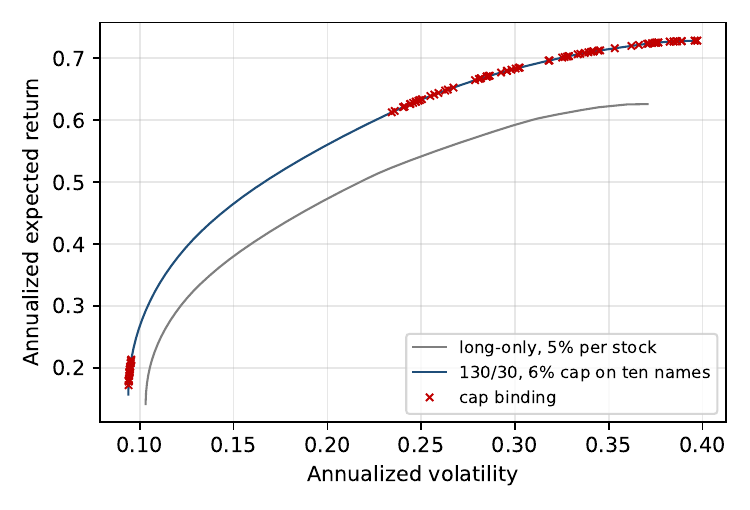}
\caption{The frontier of the 130/30 book of Section~\ref{sec:worked} against the
long-only book with the same $5\%$ limit per stock, both filled in between the turning
points. Crosses mark the turning points at which the $6\%$ cap on the ten
technology names binds (\code{make\_figures.py worked-example}).}
\label{fig:worked}
\end{figure}

The group cap binds over part of the frontier and is released elsewhere, both events of
Section~\ref{sec:ineq}; the gross cap binds at every turning point. The data carry the
survivorship bias of Section~\ref{sec:data}, so the maximum-Sharpe book, at a
risk-free rate of zero, illustrates the interface, not an investment. Figure~\ref{fig:worked} sets the book against the
long-only one with the same $5\%$ limit.

\section{Numerical experiment}
\label{sec:experiment}

The experiments answer three questions, in this order: whether the trace is correct
(Section~\ref{sec:exactness}); whether its speed on large problems comes from the structured
solve rather than from bookkeeping (Section~\ref{sec:scaling}); and
how it compares with the alternatives, a QP swept over a grid, a parametric QP solver
and the existing open CLAs (Sections~\ref{sec:clarabel}--\ref{sec:existing}). A real
S\&P 500 frontier closes the section (Section~\ref{sec:empirical}); further checks are in
Section~\ref{sec:degeneracy} and the supplementary material.
Table~\ref{tab:timings} collects the timings, each a median of repeated runs in a fresh
interpreter; Computational details says how they were taken and how far they vary.

\paragraph{The S\&P~500 data.}
\label{sec:data}
The real-data experiments, here and in Section~\ref{sec:worked}, use a frozen snapshot kept with the replication materials, not with the
package: $N = 494$ assets over $T = 1213$ trading days, 2021-07-30 to 2026-05-29, in
\replfile{figures/data/sp500_pct_returns.parquet}{sp500\_pct\_returns.parquet}
(SHA-256 \texttt{b5faa522\ldots9937e}), produced once by
\replfile{fetch_sp500.py}{fetch\_sp500.py} and kept for provenance. That script took the
index constituents on the day it ran, downloaded their split- and dividend-adjusted
closes from \pkg{yfinance}, dropped names missing more than $5\%$ of the days and
forward-filled short gaps. The universe is the index at the end of the window, with
survivorship bias, so it serves only as a realistic covariance, not as evidence about
investment performance.

\subsection{Correctness: a reference solver and a KKT certificate}
\label{sec:exactness}

On $40$ real assets of the S\&P~500 data above we re-solve \eqref{eq:qp} with
\pkg{OSQP} \citep{stellato2020}, polished and at tight tolerances, at the midpoint of
every segment of the trace and compare with the interpolated CLA weights, which tests the partition of every segment
against an independent solver. The median discrepancy is
$2\times10^{-15}$ and the largest $6\times 10^{-8}$, at one midpoint
(\target{validate-exact}); the certificate below, which uses no solver, bounds the
trace's own error more tightly. Three constrained frontiers on a $30$-asset factor
market match the same reference QP to $2\times10^{-12}$ or better
(\target{validate-constraints}): a neutrality row, which makes the first vertex a linear
program; per-sector caps, an inequality active along most of the path; and a $130/30$
book whose gross-exposure cap (Section~\ref{sec:leverage}) the reference QP models with
auxiliary variables $t \ge \lvert w\rvert$, independently of the lift. The factor backend
matches the dense trace of the same $\Sig$ on ill-conditioned models ($\Delta$ with
condition numbers up to $10^{14}$, loadings collinear to within $10^{-10}$, and the full
rank $K = n = 120$): the same turning points, weights equal to within
$1.0\times10^{-12}$, and KKT residuals of at most $1.0\times10^{-13}$
(\target{validate-factor}).

A reference solver only shows that two codes agree; a KKT certificate tests the trace
itself (\target{validate-kkt}). At three interior points of every segment of nonzero
length (a tie leaves a segment with no interior), and at two values of $\lambda$ above
the first turning point, it reads the active set off the interpolated weights, solves
stationarity on the free coordinates for the multipliers, and measures primal
feasibility, stationarity, dual feasibility and complementary slackness. Neither the
partition nor the multipliers come from \pkg{cvxcla}, and $\Sig$ is always an explicit
dense matrix, never the backend that traced the frontier. Where the free coordinates
leave the multipliers undetermined, at a vertex with no free weight or where two active
rows coincide on the free set (the budget and the gross cap do when every free leg is
long), a linear program over the remaining null space asks whether sign-feasible
multipliers exist. Over $18{,}830$ points on the thirteen traces of Table~\ref{tab:kkt},
covering every backend, the general constraints, the lifted $130/30$ problem, the
largest timed market and the worked example, no residual exceeds $2\times10^{-13}$. The
test does detect errors: weights shifted by $10^{-3}$, or paired with the $\lambda$ of
another segment, raise the residual by six to nine orders of magnitude. At run time
\pkg{cvxcla} checks each turning point for feasibility (Section~\ref{sec:degeneracy}) and ends
every trace with this certificate at the start and at the midpoint of each segment,
refusing the trace if a residual exceeds $10^{-6}$; the full certificate is a separate,
slower test, shipped as \code{cvxcla.certify}.

\begin{table}[t]
\centering
\small
\setlength{\tabcolsep}{2.5pt}
\begin{tabular}{lrrrrrr}
\hline
Problem & cond$(\Sig)$ & tested & primal & station. & dual & compl. \\
\hline
S\&P 500, $40$ assets & $2.1\times10^{2}$ & $83$ & $2\times10^{-16}$ & $1\times10^{-18}$ & $0$ & $0$ \\
S\&P 500, $494$ assets & $1.1\times10^{5}$ & $284$ & $3\times10^{-16}$ & $4\times10^{-18}$ & $0$ & $5\times10^{-27}$ \\
\quad incremental backend & $1.1\times10^{5}$ & $284$ & $7\times10^{-16}$ & $4\times10^{-18}$ & $0$ & $1\times10^{-25}$ \\
\quad last $600$ days & $4.7\times10^{5}$ & $335$ & $4\times10^{-16}$ & $6\times10^{-17}$ & $0$ & $4\times10^{-26}$ \\
\quad last $300$ days, Gram & $9.0\times10^{18}$ & $239$ & $4\times10^{-16}$ & $4\times10^{-18}$ & $0$ & $0$ \\
\quad same, ridge $10^{-5}$ & $7.2\times10^{3}$ & $239$ & $4\times10^{-16}$ & $4\times10^{-18}$ & $0$ & $7\times10^{-21}$ \\
\quad $130/30$ book & $1.1\times10^{5}$ & $737$ & $4\times10^{-14}$ & $6\times10^{-16}$ & $0$ & $1\times10^{-14}$ \\
Factor market, $320$ assets & $1.3\times10^{3}$ & $965$ & $3\times10^{-14}$ & $9\times10^{-15}$ & $0$ & $0$ \\
Factor market, $2560$ assets & $9.6\times10^{3}$ & $7679$ & $9\times10^{-14}$ & $3\times10^{-14}$ & $2\times10^{-16}$ & $6\times10^{-20}$ \\
\quad dense backend & $9.6\times10^{3}$ & $7679$ & $1\times10^{-13}$ & $2\times10^{-14}$ & $1\times10^{-16}$ & $1\times10^{-25}$ \\
$30$ assets: & & & & & & \\
\quad neutrality row & $8.3\times10^{1}$ & $98$ & $4\times10^{-14}$ & $1\times10^{-15}$ & $0$ & $0$ \\
\quad sector caps & $8.3\times10^{1}$ & $89$ & $4\times10^{-15}$ & $2\times10^{-15}$ & $0$ & $1\times10^{-15}$ \\
\quad $130/30$ cap & $8.3\times10^{1}$ & $119$ & $4\times10^{-15}$ & $8\times10^{-16}$ & $3\times10^{-16}$ & $4\times10^{-15}$ \\
\hline
\end{tabular}
\caption{Largest KKT residual of each condition (primal feasibility, stationarity,
dual feasibility, complementarity) over the points tested on a trace, three inside every segment
and two above the first turning point. Primal feasibility
is absolute; the other three are relative to
$\max(1, \lVert\Sig w\rVert_\infty, \lambda\lVert\mu\rVert_\infty)$. The factor markets
are traced with the factor backend, unless marked, and checked against their dense
$\Sig$; the $130/30$ problems, among them the book of Section~\ref{sec:worked}, are
checked in their lifted long/short form. Produced by \target{validate-kkt}.}
\label{tab:kkt}
\end{table}

\subsection{Runtime versus problem size}
\label{sec:scaling}

\begin{figure}[t]
\centering
\includegraphics[width=0.54\textwidth]{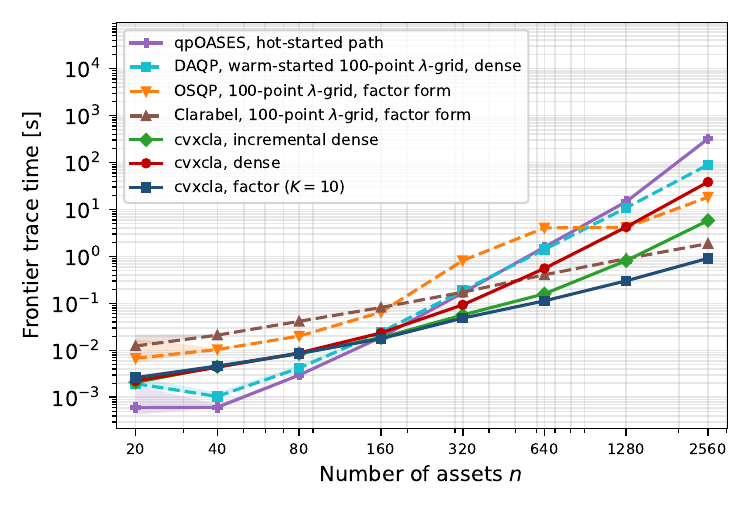}
\caption{Time to the frontier against $n$ (log--log). The curves deliver different
outputs: \pkg{cvxcla}'s dense, incremental and factor backends return every turning
point, the exact frontier; the \pkg{OSQP}, \pkg{Clarabel} and \pkg{DAQP} grids return
$100$ approximate portfolios each; and \pkg{qpOASES} follows the same exact path but returns
only its minimum-variance endpoint, so its time covers the path following alone.
Exponents $p$ of time $\approx n^p$,
fitted over the largest four sizes ($n = 320$--$2560$) with no overhead removed: $2.9$
dense, $2.2$ incremental dense and $1.4$ factor, $1.4$ \pkg{OSQP} and $1.1$
\pkg{Clarabel} on the factor form, $3.0$ \pkg{DAQP} on the dense $\Sig$, and $3.6$
\pkg{qpOASES}; they describe these sizes on
this machine, not asymptotic complexity. The grids have $100$ values of $\lambda$
(Section~\ref{sec:clarabel}), and \pkg{qpOASES} is hot-started along the whole path
(Section~\ref{sec:qpoases}).}
\label{fig:scaling}
\end{figure}

We trace the full frontier for $n$ doubling from $20$ to $2560$ assets, each from a
ground-truth $K = 10$ factor model, so the dense and factor backends run the same loop
on the same $\Sig$ and differ only in the free-block solve (\target{scaling}). On this
market the free set grows to all $n$ assets, with a median of $n/2$. The number of
turning points has no polynomial bound in general: a parametric linear program can have
exponentially many breakpoints \citep{murty1980}, and the LASSO path up to
$(3^p + 1)/2$ segments for $p$ predictors \citep{mairal2012}. Here the count stays near
$n$, at most $n + 3$ in this sweep and $486$ on the tie-heavy families of
Section~\ref{sec:degeneracy} ($n + p \le 480$), far below the iteration cap. With about
$n$ steps a dense trace costs $O(n^4)$ and a factor trace $O(n^2 K^2)$, but the measured
growth is slower than both (Figure~\ref{fig:scaling}). At small $n$ a step's fixed
overhead hides the solve, and the two backends are at parity up to $n \approx 80$.
Beyond that the factor backend pulls away. At $n=2560$ it traces the $2561$ turning
points in $0.91$~s against $38$~s, $42\times$ faster than the dense backend and $6\times$
faster than the incremental one; a separate timing on this machine's Accelerate BLAS
gives $41\times$ (\target{blas}). The ratio depends on the BLAS. With release 3.1.1,
\pkg{NumPy}'s bundled OpenBLAS in a Linux container gave about $140\times$ where
Accelerate gave $27\times$ (Computational details), because Accelerate speeds up the
large dense solves far more than the small factor ones. On the rank-$20$ factor model of the
S\&P~500 (Section~\ref{sec:empirical}), with at most $55$ of $494$ assets free, the gain
is only $1.6\times$. The factor backend never holds an $n\times n$ matrix here, and at
$n=2560$ its working memory is about $2$~MiB against $100$~MiB for the dense backend.

\paragraph{Where the speed comes from.}
\label{sec:baseline}
The incremental dense backend (Section~\ref{sec:incremental}) runs the same loop with
rank-one updates of $\Sig_{\F\F}\inv$, an $O(n^3)$ trace up to $6.6\times$ faster than
the dense one (Table~\ref{tab:timings}), with weights within $2.1\times10^{-13}$ of the
dense ones up to $n = 2560$ (\target{validate-incremental}). The factor backend's
$6\times$ over it at $n=2560$ therefore comes from the structured solve, not from cheaper
updates of a dense free block. The advantage fades as $K$ approaches $n$. At $n = 320$ the
factor backend is faster up to $K = 80$ and slower from $K = 160$ (Section~S7 of the
supplementary material, \target{rank-scaling}), which leaves it the regime real risk
models inhabit, a few tens of factors over hundreds or thousands of assets.
\label{sec:rankscaling}

\paragraph{Beyond $n = 2560$.}
From $n = 10^4$ to $10^5$, where the dense backend is impractical, we trace two
synthetic $K=10$ markets with the factor backend, and with the Gram backend on a sample
of $T = 250$ draws from each (Section~S7 of the supplementary material,
\target{large-scale}).
Where every asset turns free, memory is the limit and not time: the stored frontier
takes $9n^2$ bytes, $21$~GiB at $n = 5\times10^4$, while the factor backend needs
$234$~s, $5$~ms a step. On an equity-like market few assets are free at once, and at
$n = 10^5$ the factor backend traces $770$ turning points in $5$~s. These synthetic
markets show that the backends are feasible at this size, not how a real universe of
$10^5$ securities behaves. A user who needs only part of a large frontier can end the
trace early with \code{stop}.

\begin{table}[t]
\centering
\small
\setlength{\tabcolsep}{4pt}
\begin{tabular}{lrrrrrrrr}
\hline
 & \multicolumn{3}{c}{\pkg{cvxcla}} & & \pkg{DAQP} & \multicolumn{3}{c}{grid of $100$, factor form} \\
Problem & dense & increm. & factor & \pkg{qpOASES} & grid & \pkg{OSQP} & \pkg{Clarabel} & $14$ proc. \\
\hline
$n=320$ & $0.093$ & $0.057$ & $0.049$ & $0.17$ & $0.19$ & $0.81$ & $0.17$ & -- \\
$n=640$ & $0.55$ & $0.16$ & $0.11$ & $1.6$ & $1.4$ & $4.1$ & $0.41$ & -- \\
$n=1280$ & $4.2$ & $0.81$ & $0.30$ & $15$ & $11$ & $4.2$ & $0.90$ & -- \\
$n=2560$ & $38$ & $5.8$ & $0.91$ & $320$ & $89$ & $18$ & $1.9$ & $0.19$ \\
S\&P 500, rank $20$ & $0.021$ & $0.021$ & $0.013$ & -- & $0.63$ & $1.6$ & $0.40$ & $0.046$ \\
\hline
\end{tabular}
\caption{Time to the frontier in seconds. The synthetic markets are the $K=10$ factor
models of Section~\ref{sec:scaling}, on which every asset becomes free; the S\&P~500 row is
the rank-$20$ model of Section~\ref{sec:empirical} ($n = 494$). \pkg{cvxcla} returns every
turning point, \pkg{qpOASES} (through \pkg{CasADi}, dense $\Sig$) only the endpoint of the
same path, and a grid $100$ portfolios: \pkg{DAQP} on the dense $\Sig$, warm-started from
point to point (Section~\ref{sec:clarabel}), the others on the factor form; the last
column is the \pkg{Clarabel} grid split over $14$ processes. Produced by \target{scaling},
\target{osqp}, \target{real-frontier} and \target{parallel-grid}.}
\label{tab:timings}
\end{table}

\subsection[A general-solver baseline: a QP swept over lambda]{A general-solver baseline: a QP swept over $\lambda$}
\label{sec:clarabel}

General toolkits (\pkg{Riskfolio-Lib} \citep{riskfolio}, \pkg{skfolio}
\citep{skfolio}, \pkg{fPortfolio} \citep{fportfolio}, \pkg{CVXR} \citep{cvxr}) hand a
single risk target to a general solver, so a frontier means re-solving \eqref{eq:qp} on
a grid. We make the grid as favourable as we can: the solver is set up once, each
$\lambda$ changes only the linear term, and $100$ values of $\lambda$ are spaced equally
from the first finite turning point down to $0$, on the synthetic markets and the
S\&P~500 alike (\target{scaling}). The solvers get the factor model, as the factor backend does: with $K$ extra
variables $y = U\trans w$, the risk of \eqref{eq:factor} becomes
$w\trans D w + y\trans \Delta y$, a QP in $n + K$ variables with a diagonal Hessian and a
sparse constraint matrix. Each grid point is compared with the exact frontier at the
same $\lambda$, in its weights and in its expected return and variance. The comparison is
therefore not like for like: in Figure~\ref{fig:scaling} and Table~\ref{tab:timings} a
grid's time buys $100$ approximate portfolios, the trace's the exact frontier with all
its turning points.

In this form the warm-started \pkg{OSQP} grid is accurate to about $10^{-8}$ but costs
$14\times$ to $36\times$ the factor trace beyond $n=160$, with an iteration count that
varies irregularly with $n$. The interior-point solver \pkg{Clarabel} \citep{goulart2024}
needs about ten iterations per point at every size. From $n=320$ it is faster than
\pkg{OSQP}, but it still takes $2.1\times$ as long as the factor trace at $n=2560$, and it is only as
accurate as its tolerance. At the default settings the variance read off a grid
portfolio is off in the third digit, and tightening the tolerances costs little time but
does not reach round-off. On the S\&P~500, with few assets free at once, the trace is far
cheaper: the \pkg{Clarabel} grid takes $31\times$ as long and the \pkg{OSQP} grid
$124\times$ (\target{osqp}).

An active-set solver can be warm-started along a grid, as an interior-point solver
cannot. \pkg{DAQP} \citep{arnstrom2022}, a dual active-set solver for dense QPs, is set up
once on $\Sig$, and each solve starts from the working set the previous one ended on
(\target{scaling}), so a step to the next grid point costs about as many active-set
changes as the frontier has turning points in between: $10$ to $79$ iterations per point
from $n=320$ to $2560$, against hundreds to thousands for \pkg{OSQP}. Its solutions are
active-set solutions, within $2\times10^{-9}$ of the exact frontier. It is the closest a
grid comes to the trace. Up to $n=80$, where \pkg{cvxcla}'s per-step overhead in Python
dominates, it is faster than the dense trace, and at $n=160$ about as fast. Beyond that
it is slower, $2.0\times$ the dense trace at $n=320$ and $2.3\times$ at $n=2560$, and
$98\times$ the factor trace there, since it has no use for the factor structure. On the
S\&P~500 it takes $48\times$ as long as the factor trace (\target{osqp}).

A grid parallelizes; the trace does not. Split over $14$ processes
(\target{parallel-grid}), the $100$-point \pkg{Clarabel} grid takes a fifth of the factor
trace's time at $n=2560$, and more than three times as long on the S\&P~500.

These comparisons favour the grid, because $100$ portfolios are a much coarser object
than the frontier. At $n=2560$ the trace returns $2561$ turning points, exact to
round-off, with the segments between them in closed form. An interior-point grid pays
the same for every point, since each solve starts afresh, so a grid with as many points
as the frontier has turning points would cost about $25$ times the one timed here: about
$48$~s serially, $50\times$ the factor trace, and about $5$~s on $14$ processes, still
$5\times$ the trace. It would still return approximate portfolios at fixed values of
$\lambda$, not the turning points. On the rank-$20$ S\&P~500 model the frontier has
$89$ turning points, about as many as the grid has points, and the serial
\pkg{Clarabel} grid already takes $31\times$ as long as the trace. For a single risk target a general solver is the natural choice. For the
whole frontier the trace costs less than a serial \pkg{OSQP} or \pkg{Clarabel} grid of
$100$ approximate portfolios on every problem here, and far less than a grid of the same
resolution.

\subsection{A parametric QP solver}
\label{sec:qpoases}

\pkg{qpOASES} \citep{ferreau2014} solves parametric QPs by an online active-set
strategy: a hot start from one QP to the next follows the homotopy between them and
changes the working set at every breakpoint. Run through \pkg{CasADi}
\citep{andersson2019} and hot-started from above the first finite turning point to
$\lambda = 0$ (\target{scaling}), it walks the same path as the CLA. On every scaling
problem it makes exactly as many working-set changes as \pkg{cvxcla} reports turning
points, and its endpoint matches the minimum-variance portfolio to round-off, so it is an
independent check as well as the closest alternative. Its constraint model, box bounds
and two-sided general rows, is at least as general as that of \pkg{cvxcla}, and its
homotopy can move the bounds as well as the linear term. But it takes the Hessian as a
matrix, so a factor model reaches it only through auxiliary variables; a gross-exposure
cap has to be rewritten by the user, with a singular Hessian in the lifted variables; and
through \pkg{CasADi} it returns only the endpoint, not the turning points.

For speed we compare like with like, both codes on the dense $\Sig$ and on the same
linear algebra: \pkg{CasADi}'s \pkg{qpOASES} plugin links Apple's Accelerate, the BLAS
and LAPACK that \pkg{NumPy} and so \pkg{cvxcla} use here (\target{blas}). Its times
include \pkg{CasADi}'s interface, a small share at one call per trace. On small problems
\pkg{qpOASES} is faster, by a factor of several up to $n=80$, where \pkg{cvxcla}'s Python
per-step overhead dominates; the two meet near $n=200$, and at $n=2560$ \pkg{qpOASES}
takes $8\times$ as long as the dense backend (Table~\ref{tab:timings}).

\subsection{Existing CLA implementations}
\label{sec:existing}

The open-source CLA most practitioners use is the Python~3 port in
\pkg{PyPortfolioOpt}~1.6.0 \citep{pyportfolioopt} of the code of \citet{bailey2013}. It
accepts box bounds and an implied budget on a dense covariance, so
\target{existing-cla} runs it, as shipped, against \pkg{cvxcla}'s dense backend on the
long-only problems of this paper: the S\&P~500 problems of Sections~\ref{sec:exactness}
and~\ref{sec:empirical} and the factor markets of Figure~\ref{fig:scaling} up to $n=320$
(Section~S5.3 of the supplementary material). \pkg{PyPortfolioOpt} is about $3\times$ slower at $n=20$ and
over $100\times$ at $n=320$ and on the $494$-asset S\&P~500, and the gap grows with $n$.
On four of the seven problems its frontier misses turning points of \pkg{cvxcla}'s, by
up to $6.5\times10^{-3}$ in a weight; every portfolio it returns lies on
\pkg{cvxcla}'s frontier. A companion note \citep{schmelzer2026comparison} studies the
same code on the same machine and finds that most of the gap comes from solving a
separate linear system for each candidate asset, so that any vectorized event search
closes most of it.

Checked against \pkg{Clarabel} on $90$ problems in eight families (Section~S5.2 of the
supplementary material), \pkg{PyPortfolioOpt} returns the efficient frontier on $24$ of the $57$
feasible well-posed problems and the R package \pkg{CLA}~0.96-3 \citep{rcla} on all
$57$; on the $30$ degenerate ones (identical or tied returns, duplicated assets, a
rank-deficient sample covariance) \pkg{PyPortfolioOpt} raises an error on $24$ and the R
package is efficient on $2$. \pkg{cvxcla} returns the efficient frontier on all $87$.
The failures are those of the implementations, not of the algorithm.

\subsection[Empirical example: the SP 500 frontier]{Empirical example: the S\&P 500 frontier}
\label{sec:empirical}

From the full-history sample moments of the snapshot described at the start of this
section, with a covariance of condition number about $1.1\times 10^{5}$, the CLA traces the long-only frontier, $96$ turning points, in about $22$~ms
(\target{real-frontier}). Its free set is small, at most $55$ of the $494$ assets, so each
dense step is cheap. A rank-$20$ factor approximation (the top $20$ eigenpairs and the
diagonal remainder) traces $89$ turning points in $13$~ms, against $21$~ms for the dense
backend on the same rank-$20$ matrix. Its frontier is close to the full one but not the
same: at $201$ expected returns spanning both, the weights differ by at most $0.061$
(median $0.022$), and the rank-$20$ portfolio, held under the full sample covariance, has
a volatility at most $1.3\%$ above the least attainable at that return (median
$0.22\%$); the model itself misjudges that volatility by $-0.9\%$ to $+0.4\%$. On the
last $300$ days ($T = 300 < n = 494$) the Gram backend (Section~\ref{sec:gram}) and the
dense one trace the same $81$ turning points, with weights within $3\times10^{-14}$; the
Gram backend takes $38$~ms against $27$~ms without a ridge, and both take $19$~ms with a
ridge of $10^{-5}$. A $494\times494$ matrix is small and $T = 300$ is not small against
$n = 494$, so neither case in which the Gram backend pays off holds here.
\pkg{cvxcla} controls only the computational error: an exact frontier of a noisy
estimate is still noisy, and which estimate to trace is a statistical choice outside
the package.

\section{Conclusion}
\label{sec:conclusion}

The Critical Line Algorithm computes the whole mean--variance frontier by walking its
piecewise-linear path from the maximum-return to the minimum-variance portfolio. Its
degenerate critical values have long been the hard part. Most parametric methods assume
them away \citep{arseneau1999}; others resolve them with an auxiliary quadratic program,
by perturbation, or, in pivoting and active-set methods for quadratic programs, by
least-index rules. Proposition~\ref{prop:termination} shows that the walk
resolves them by itself. Its lowest-index event is Murty's least-index pivot on the
problem that fixes the next segment, so for a positive-definite covariance the walk is
finite in exact arithmetic when the active constraints are linearly independent. Proposition~\ref{prop:lift} extends the walk
to a gross-exposure cap: a trace that completes loses no turning point.

The design reaches beyond portfolios. The CLA is an algorithm over an abstract quadratic
form, not over a stored matrix. The walk needs chiefly a product with $\Sig$ and a solve
on a principal block that changes at every turning point. Any covariance that implements
the five members of the protocol gets the exact frontier from the same loop, whether it comes from a risk
model, a data matrix or a structured operator. The scope paragraph of
Section~\ref{sec:bland} says which other parametric quadratic programs share the tie
result.

A structured backend pays off where the free set is large. In the most favourable case,
a factor market of $2560$ assets that all become free, the factor backend is about $6$
times faster than the incremental dense backend and $42$ times faster than the plain
dense one (Table~\ref{tab:timings}). It also beats a serial grid of only $100$
approximate portfolios from a general solver, and a grid as fine as the frontier would
cost about $50$ times as much as the trace. On the S\&P~500 few assets are free at once and the gain
is small, but the exact trace is still far cheaper than a grid. A warm-started active-set solver comes closest to the trace, and beyond a few
hundred assets even its grid costs more than the whole frontier.

The proofs have limits. Termination is proved for the walk in exact arithmetic under
linear independence, and for the lifted walk only at ties where the cap binds with a
positive multiplier. A singular covariance, dependent constraints at a tie, and a cap
that is slack or binds with a zero multiplier are safeguarded and stress-tested but not proved
(Table~\ref{tab:coverage}). The code also agrees with the walk of
Proposition~\ref{prop:termination} only where its margins exceed its thresholds
(Section~\ref{sec:degeneracy}).

Two practical limitations remain. Below about $200$ assets the per-step overhead of
Python dominates, about $0.1$~ms per turning point for $20$ to $80$ assets, and
\pkg{qpOASES}, which follows the same path, is faster. A whole frontier there still takes
under $25$~ms ($n=160$), so the overhead matters only when many frontiers are traced in a
loop, and a compiled event scan would remove most of it. The second limitation is that a
change in $\mu$ or $\Sig$ needs a full new trace; the walk cannot be warm-started from
the old one. Warm starting would serve resampling and rolling estimation, and we leave
it to future work. It needs a test that the old turning point's partition is still
optimal for the new data, and a walk restarted from there.

\section*{Computational details}
\addcontentsline{toc}{section}{Computational details}

This paper describes \pkg{cvxcla}~3.1.3 \citep{cvxcla}, and every result in it was
computed with that release and \pkg{highspy}~1.16.1, on Python~3.14.6 and an Apple
M4 Pro (14 cores, 48~GB of memory) running macOS~26.6.2, with \pkg{NumPy}~2.4.6 and
\pkg{SciPy}~1.17.1 linked against Apple's Accelerate BLAS. The
comparisons use
\pkg{OSQP}~1.1.3, \pkg{Clarabel}~0.11.1, \pkg{DAQP}~0.12.1, the \pkg{qpOASES} bundled with
\pkg{CasADi}~3.8.1, and the \code{CLA} of \pkg{PyPortfolioOpt}~1.6.0. The figures use \pkg{matplotlib}~3.11.0, and the return data are
read with \pkg{pandas}~3.0.3 and \pkg{pyarrow}~24.0.0. The comparisons on $90$ problems
of Section~S5 of the supplement ran on Python~3.12.13 instead. Each script pins its interpreter and locks its dependencies.

\paragraph{Software availability.}
\pkg{cvxcla} is released under the MIT license on PyPI,
\url{https://pypi.org/project/cvxcla/}. Release~3.1.3 is
archived on Zenodo \citep{cvxcla} under \doi{10.5281/zenodo.25267066}, and every release
under \doi{10.5281/zenodo.22209208}; the source is developed at
\url{https://github.com/cvxgrp/cvxcla}, and every source link to the package in this
paper points to the release tag \code{v3.1.3}. Its test suite, some $1{,}000$ unit and
property-based tests, enforces full line coverage of the library.

\paragraph{Reproducing the results.}
Every figure and table, and every number outside Section~S5 and the block-diagonal
backend, is produced by one script, \code{make\_figures.py}, run against the released
package, unchanged. The replication materials, the folder
\repltree{} frozen by the tag \code{\replref}, hold it with its locked environment, the
returns snapshot, the console output of a full run, the comparison scripts of
Section~\ref{sec:existing} and Section~S5, the block-diagonal backend of Section~\ref{sec:custom}, and
the code listings of Section~\ref{sec:usage} with a few the paper does not print, which
\target{article-code} runs against their recorded output; \code{replication/README.md}
says how to run them. The script declares the versions above as inline
(PEP~723) metadata, so with \pkg{uv} installed
\begin{codeblock}
\begin{codeinput}
uv run make_figures.py all
\end{codeinput}
\end{codeblock}
installs them into an isolated environment and rebuilds everything. A target name in
place of \code{all} rebuilds one artifact, and \code{all -{}-quick} skips the scaling sweeps
and the single-thread timings, which take most of the full run of $134$ minutes on the
machine above; the quick run takes a few minutes. Random inputs are drawn from fixed seeds and the S\&P 500 returns
are a committed snapshot (Section~\ref{sec:data}), so the run needs no network access
once the packages are installed. Timings will differ elsewhere; the turning-point counts and accuracy figures should
agree up to round-off. On Linux (Debian, \pkg{NumPy}'s OpenBLAS, in a container on the
same machine, with release~3.1.1) the correctness checks of Section~\ref{sec:exactness}
and Section~S6 find the same turning points, with a worst KKT residual of
$3.5\times10^{-13}$ against $1.1\times10^{-13}$. There the step \code{blas} timed the
$n=2560$ traces at $272$~s (dense) and $1.9$~s (factor), against $40$~s and $1.5$~s on
macOS with the same release. These four timings, and the ratios of
Section~\ref{sec:scaling} taken from them, are the only ones not taken with the setup
above.

\paragraph{Timings.}
Each timing is a median of repeated runs in a fresh interpreter, with each method's
default threading; restricting \pkg{cvxcla} to one BLAS thread leaves the comparisons
with the single-threaded solvers unchanged (\target{threads}). All of them come from one
complete run. An earlier complete run, with release~3.1.1 on Python~3.12.13, found the
same turning points, counts and accuracy figures throughout; its \pkg{cvxcla} timings
were longer, those of the factor backend by up to $40\%$, while those of the other
solvers agree to within about $15\%$. The ratios of Section~\ref{sec:experiment} are
indicative to that extent. The replication materials give the spread of every timing.

\backmatter

\bmhead{Acknowledgements}

The author thanks Stephen Boyd, Trevor Hastie and Philipp Schiele. The first versions of the
solver were implemented while the author stayed for a sabbatical at Boyd's group
at Stanford University.

\section*{Declarations}

\bmhead{Funding} The author declares that no funds, grants, or other support were received
during the preparation of this manuscript.

\bmhead{Competing interests} The author develops and maintains \pkg{cvxcla}, the
open-source package this article describes and evaluates against other software. The
package is free under the MIT license. The author has no other relevant financial or
non-financial interests to disclose.

\bmhead{Ethics approval and consent to participate} Not applicable.

\bmhead{Consent for publication} Not applicable.

\bmhead{Code and data availability} \pkg{cvxcla} is released under the MIT license on
PyPI, \url{https://pypi.org/project/cvxcla/}, and archived on Zenodo \citep{cvxcla}. The
script that reproduces every figure, table
and number of this paper, and the snapshot of S\&P~500 returns it reads, are at
\repltree{}, frozen by the tag \code{\replref}; the section on computational details
describes them.

\bmhead{Materials availability} Not applicable.

\bmhead{Author contribution} Thomas Schmelzer is the sole author and conceived the
work, wrote the software, ran the experiments and wrote the manuscript.

\begin{appendices}
\section[Proof of the termination proposition]{Proof of Proposition~\ref{prop:termination}}
\label{sec:proof}

Throughout, the walk is the one of Proposition~\ref{prop:termination}: exact arithmetic,
every threshold zero, no iteration cap. A partition (free set, blocked bounds, active
rows $\Sset$) is \emph{valid} at $\lambda$ when its segment respects the bounds and the
inactive rows and its multipliers have the right signs. A valid partition satisfies the
KKT conditions of \eqref{eq:qp}, which are sufficient, so its segment is optimal there.

\begin{lemma}\label{lem:valid}
Every partition the walk visits at $\lambda$ is valid at $\lambda$, and all partitions
it visits at one $\lambda$ have the same solution $w(\lambda)$ and the same multipliers.
\end{lemma}

\begin{proof}
By induction on the steps. The first partition is valid for all large $\lambda$ by
hypothesis. On a segment a valid partition stays valid until one of its conditions,
each affine in $\lambda$, reaches zero with a violating slope, which is an event; the
partition is then valid at that $\lambda^{\star}$ by continuity. A flip at
$\lambda^{\star}$ changes the status of one coordinate whose condition is zero there, so
the solution and multipliers of the old partition at $\lambda^{\star}$ satisfy the new
reduced system at $\lambda^{\star}$. That system is nonsingular: its free block is a
principal submatrix of $\Sig \succ 0$, and by the independence hypothesis the active rows
have full row rank on the free set. So they are its solution, and the new partition,
with the same values, is valid at $\lambda^{\star}$. When the walk leaves
$\lambda^{\star}$, it does so on a partition valid just below it, by the pivoting rule
below, and that partition is valid on its segment as before.
\end{proof}

\paragraph{Leaving is permanent.}
Each condition of a partition is affine in $\lambda$. An event fires at
$\lambda^{\star}$ only when one of them is zero there and its slope is nonzero with the
sign that violates it below $\lambda^{\star}$ (the strict inequalities of
Table~\ref{tab:pivots}); a condition with zero slope is constant and never fires. An
affine function with nonzero slope that crosses zero stays on the wrong side, so a
partition left at $\lambda^{\star}$ is invalid at every $\lambda < \lambda^{\star}$.
In floating point the slope floor of Section~\ref{sec:events} stands in for the test
that a slope is nonzero. Since $\lambda$ never
increases, a partition can recur only at the same $\lambda^{\star}$, within a tie.

\paragraph{The direction problem at a tie.}
Fix $\lambda^{\star}$. Because $\Sig \succ 0$ the optimiser
$w^{\star} = w(\lambda^{\star})$ is unique, and by linear independence so are its
multipliers. Constraints with slack, or holding with a nonzero multiplier, cannot fire
at $\lambda^{\star}$, and every partition the walk visits there keeps their status; let
$E$ stack the gradients of the latter together with $A$. The partitions differ only on
the set $T$ of tied constraints, those holding with a zero multiplier, written
$c_t\trans w \le \text{const}$ (with $c_t = \pm e_i$ for a bound). Below $\lambda^{\star}$
the walk follows a segment $w(\lambda^{\star} - \tau) = w^{\star} + \tau d$, $d = -\beta$,
on which the multipliers are affine in $\tau$ too, $\nu(\tau) = \nu^{\star} + \tau\nu'$.
Substitute both into the KKT conditions of \eqref{eq:qp} and keep the terms of order
$\tau$. Stationarity gives $\Sig d + \mu + E\trans \nu'_E + C_T \nu'_T = 0$. A
constraint in $E$ keeps a nonzero multiplier for small $\tau$, so it stays active and
$E d = 0$. A tied constraint has slack $-\tau\, c_t\trans d$ and multiplier
$\tau\,\nu'_t$, so feasibility, the sign of the multiplier, and complementary slackness
require $c_t\trans d \le 0$, $\nu'_t \ge 0$, and $(c_t\trans d)\,\nu'_t = 0$. These are
the KKT conditions of the strictly convex QP
\[
\min_d\; \tfrac12\, d\trans \Sig d + \mu\trans d
\quad\text{subject to}\quad E d = 0,\quad c_t\trans d \le 0 \;\; (t \in T),
\]
so $d$ is its unique solution, the classical directional derivative of a parametric
program without strict complementarity \citep{jittorntrum1984, bonnans2000}.

\paragraph{The complementarity problem.}
Let $E$ have linearly independent rows, let $Z$ be a basis of its null space, and let
$C_T$ collect the columns $c_t$, $t \in T$. Every $d$ with $Ed = 0$ is $d = Zy$, and the
direction problem becomes $\min_y \tfrac12\, y\trans H y + \mu\trans Z y$ subject to
$C_T\trans Z y \le 0$, with $H = Z\trans \Sig Z \succ 0$ because $\Sig \succ 0$ and $Z$
has full column rank. Its KKT conditions, with slacks $s = -C_T\trans Z y$ and
multipliers $\nu \ge 0$, eliminate $y = -H\inv Z\trans(\mu + C_T \nu)$ and leave the
linear complementarity problem
\begin{gather*}
s = q + M\nu, \qquad s \ge 0,\; \nu \ge 0,\; s\trans\nu = 0, \\
M = C_T\trans Z H\inv Z\trans C_T,\qquad q = C_T\trans Z H\inv Z\trans \mu .
\end{gather*}
$M$ is positive semidefinite, and positive definite exactly when $Z\trans C_T$ has full
column rank. Suppose $Z\trans C_T\, x = 0$. Then $C_T x$ lies in the null space of
$Z\trans$, which is the row space of $E$, so $C_T x = E\trans z$ for some $z$, and
$[\,E\trans,\ C_T\,]\,(-z, x) = 0$. The hypothesis that the gradients of $E$ and of the
tied constraints are linearly independent forces $z = 0$ and $x = 0$. Hence $M \succ 0$,
and in particular $M$ is a P-matrix: every principal minor is positive.

\paragraph{The correspondence with the implementation.}
Each tied constraint $t$ contributes one complementary pair $(s_t, \nu_t)$, and each
coordinate carries at most one tied constraint: a weight with $\lb_i < \ub_i$ sits on at
most one of its bounds, a weight with $\lb_i = \ub_i$ would sit on both, with gradients
$\pm e_i$ that the independence hypothesis excludes, and a row of $G$ is one inequality. So the coordinates order the
pairs, assets before inequality rows, and this order does not depend on the partition.
Table~\ref{tab:pivots} lists the six event types of the event scan
(\srcfile{src/cvxcla/_events.py}{\_events.py}) and the pair each one acts on.

\begin{table}[t]
\centering
\small
\setlength{\tabcolsep}{4pt}
\begin{tabular}{llll}
\hline
Event (column) & Status of $t$ & Basic & Fires at $\lambda^{\star}$ when \\
\hline
free weight reaches its upper bound (0) & released & $s_t$ & $\beta_i < 0$ \\
free weight reaches its lower bound (1) & released & $s_t$ & $\beta_i > 0$ \\
blocked weight leaves its upper bound (2) & enforced & $\nu_t$ & $\delta_i < 0$ \\
blocked weight leaves its lower bound (3) & enforced & $\nu_t$ & $\delta_i > 0$ \\
inactive row binds (0, row block) & released & $s_t$ & $g_j\trans\beta < 0$ \\
active row releases (1, row block) & enforced & $\nu_t$ & $\eta^{\beta}_j > 0$ \\
\hline
\end{tabular}
\caption{The six event types of the event scan and the complementary pair each one
pivots. A coordinate's status admits one event type at a time, so a coordinate index
identifies the pair.}
\label{tab:pivots}
\end{table}

\begin{lemma}\label{lem:pivot}
Under the hypotheses of Proposition~\ref{prop:termination}, fix a tie $\lambda^{\star}$.
\begin{enumerate}\setlength{\itemsep}{1pt}
\item[(i)] Every partition the walk visits at $\lambda^{\star}$ is a complementary basis
of the complementarity problem, with $s_t$ basic when $t$ is released (a free weight, an
inactive row) and $\nu_t$ basic when it is enforced (a blocked weight, an active row),
and the $\beta$-system of the partition yields that basis's basic solution.
\item[(ii)] An event fires at $\lambda^{\star}$ on that partition exactly when the
basic variable of its pair is negative.
\item[(iii)] Flipping the status of one coordinate is a simple principal pivot on its
pair. The pivot element is positive, and after the pivot the basic variable of that
pair is positive.
\end{enumerate}
\end{lemma}

\begin{proof}
(i) Write $J$ for the enforced tied constraints. The $\beta$-system of a partition
(Section~\ref{sec:blockelim}) holds the active rows and the blocked weights as equalities
and leaves the rest free; at $\lambda^{\star}$ its slope is that of the KKT system of the
direction problem with the constraints of $E$ and of $J$ held as equalities and the other
tied constraints dropped. That system sets $\nu_t = 0$ for released $t$ and $s_t = 0$ for
enforced $t$, which is the complementary basis named in (i); its basic solution solves
$M_{JJ}\,\nu_J = -q_J$ with $s = q + M\nu$, and $M_{JJ}$ is nonsingular because $M$ is a
P-matrix. Both systems have unique solutions, so they agree: the released constraints'
basic variables are $s_t = -c_t\trans d$, the enforced ones' are $\nu_t = \nu'_t$.

(ii) A constraint with slack, or active with a nonzero multiplier, keeps the sign of its
condition for small $\tau$, so only tied constraints can fire at $\lambda^{\star}$. For a
tied $t$ the condition the walk tests is zero at $\lambda^{\star}$, and on the segment
$w^{\star} + \tau d$ of the partition it equals $\tau$ times the basic variable of
$t$: the slack $-\tau\,c_t\trans d$ of a released constraint, or the multiplier
$\tau\,\nu'_t$ of an enforced one. It turns negative as $\lambda$ falls, which is what
an event records (Table~\ref{tab:pivots}), exactly when that basic variable is negative.
A basic variable equal to zero gives a condition that is identically zero on the
segment and fires no event.

(iii) A flip moves one coordinate between released and enforced, so it exchanges $s_t$
and $\nu_t$ in the basis and leaves the other pairs as they were: a simple principal
pivot on $t$. The current tableau is a principal pivot transform of $M$, which is again a
P-matrix \citep{cottle2009}, so its diagonal entry at $t$, the pivot element, is
positive. If $x_t < 0$ is the basic variable before the pivot, its complement takes the
value $-x_t/m'_{tt} > 0$ after it.
\end{proof}

All partitions visited at $\lambda^{\star}$ hold the same portfolio $w^{\star}$ and the
same multipliers; they differ only in which of the tied variables, all zero at
$\lambda^{\star}$, are called basic. They are distinct bases of one complementarity
problem, not distinct portfolios, and a step between two of them is a segment of zero
length. By (iii), the coordinate just flipped does not fire on the next partition.
The three guards the code adds against round-off
(\srcfile{src/cvxcla/_events.py}{\_events.py}) are therefore vacuous in this walk:
\code{mask\_echo} drops, for the next partition only, the reverse event at
$\lambda^{\star}$ of the coordinate just flipped, which by (iii) does not fire; \code{fire\_overdue} moves only events above the current
$\lambda$, and by Lemma~\ref{lem:valid} a condition that holds at $\lambda$ crosses zero
at or below it; and \code{roundoff\_events\_at\_zero}, with its noise level at zero,
moves only events already at $\lambda = 0$.

\paragraph{The pivoting rule.}
When several events fire at $\lambda^{\star}$, \code{select\_next\_event}
(\srcfile{src/cvxcla/pathtracer.py}{pathtracer.py}) flips the one with the lowest
coordinate index, assets before inequality rows, and changes the status of that
coordinate alone. By Lemma~\ref{lem:pivot} this is a simple principal pivot on the
lowest-index pair whose basic variable is negative, in an order of the pairs fixed for
the whole tie: Murty's least-index method \citep{murty1974}, which terminates on every
linear complementarity problem with a P-matrix, for every $q$, every fixed order of
the pairs and every starting complementary basis \citep{murty1974, cottle2009}; the last
matters, because the walk enters a tie on whatever partition it arrives with. Two
options change the order and keep it fixed: under a gross-exposure cap the cap's events
come first (Section~\ref{sec:leverage}), and the optional \code{stop} coordinate of
Section~\ref{sec:scaling} wins a tie, the trace ending at its event. The pivot depends
only on the current partition, so a partition repeated at $\lambda^{\star}$ would repeat
forever; none is, and the walk reaches a basis whose basic variables are all
nonnegative. That basis solves the complementarity problem, whose solution is unique
because $M$ is a P-matrix, so its slope is the direction $d$ of the next segment, and the
walk leaves $\lambda^{\star}$ on a partition valid just below it. No event of that
partition fires at $\lambda^{\star}$, so the next turning point lies strictly below it
and the segment has positive length.

\paragraph{Termination.}
Each segment of positive length uses a partition never used before, and there are
finitely many partitions; each tie between two such segments takes finitely many steps.

\section[Proof of the lift proposition]{Proof of Proposition~\ref{prop:lift}}
\label{sec:liftproof}

\paragraph{The lifted problem.}
Write $x$ for the legs, $w = Px$, and (L) for the lifted program of
Section~\ref{sec:leverage}: \eqref{eq:qp} in $x$, with covariance $P\trans\Sig P$, mean
$P\trans\mu$, rows $AP$ and $GP$, the cap row $\mathbf{1}\trans x \le c$ and the leg
boxes. (L) and the capped form of \eqref{eq:qp} have the same optimal value at every
$\lambda$. If $x$ is feasible for (L), then $Px$ is feasible for the capped problem with
the same objective, since $\lVert Px\rVert_1 \le \mathbf{1}\trans x$. Conversely, a
feasible $w$ lifts to a feasible point of (L), with legs $x_i^+ = \max(w_i, 0)$ and
$x_i^- = \max(-w_i, 0)$. So $P$ maps every optimiser of (L) to the optimiser $w^\star(\lambda)$
of the capped problem, which is unique because $\Sig \succ 0$.

\paragraph{The idle leg's multiplier.}
Let $\phi = \Sig w - \lambda\mu + A\trans\nu + G\trans\eta_G$ be the gradient of the
Lagrangian in $w$ without the cap and the box, and $\zeta \ge 0$ the cap's multiplier
($\zeta = 0$ while the cap is slack). The multiplier of the lower bound of a leg, its
reduced gradient, is $r_{i^+} = \phi_i + \zeta$ for the long leg of asset $i$ and
$r_{i^-} = -\phi_i + \zeta$ for the short one, which gives \eqref{eq:legsum} of
Section~\ref{sec:leverage}, $r_{i^+} + r_{i^-} = 2\zeta$.
A free leg has $r = 0$, and a leg at its upper bound has $r = -\pi$ with $\pi \ge 0$
when its partition is valid. If $k$ is idle and $k'$ is the other leg of its asset, then
\eqref{eq:legsum} gives
\begin{equation}\label{eq:idle}
r_k = 2\zeta + \pi_{k'},
\end{equation}
with $\pi_{k'} = 0$ when $k'$ is free. On a segment every term of \eqref{eq:idle} is
affine in $\lambda$.

\paragraph{(i) No asset has both legs off zero.}
At the start, no asset has both legs off zero. A leg leaves its lower bound only through
its own leave event, which is dropped while the other leg of its asset is off its lower
bound. So the property holds at every partition the walk visits. The free legs therefore
belong to distinct assets, and the free block is $S\,\Sig_{JJ}\,S$ for the set $J$ of
their assets and a diagonal sign matrix $S$. That block is positive definite. Together
with the independent active rows, it makes every reduced system nonsingular.

\paragraph{(ii) A dropped event never fires alone.}
Let $k$ be idle, and let its event fire at $\lambda_1$ on a partition whose conditions
hold at $\lambda_1$; the first paragraph of (iii), which uses only (i), shows that this
is always the case, so (ii) and (iii) hold together by induction over the steps. Then $r_k(\lambda_1) = 0$,
and $r_k$ becomes negative as $\lambda$ falls below $\lambda_1$. By \eqref{eq:idle},
$2\zeta(\lambda_1) + \pi_{k'}(\lambda_1) = 0$ with both terms non-negative, so both
vanish. The slope of $r_k$ is twice that of $\zeta$ plus that of $\pi_{k'}$, so one of
the two becomes negative below $\lambda_1$ as well. If it is $\zeta$, the cap row releases
at $\lambda_1$. A row event is never dropped. If it is $\pi_{k'}$, then $k'$ leaves its
upper bound at $\lambda_1$. That event is not dropped either, because the other leg of
$k'$'s asset is $k$, which is at its lower bound.

\paragraph{(iii) Every segment is optimal.}
Call a partition valid at $\lambda$ when all its conditions hold there: the bounds and
the inactive rows, and the signs of all multipliers, those of the idle legs included.
Fix a turning point $\lambda^\star$, reached on a partition that is valid just above it,
hence at $\lambda^\star$ itself by continuity. Each flip at $\lambda^\star$ changes the
status of one coordinate whose condition is zero there: a free leg on its bound, a
blocked leg's multiplier, an inactive row's slack, or an active row's multiplier. The
solution and multipliers of the old partition at $\lambda^\star$ therefore satisfy the
new reduced system at $\lambda^\star$. That system is nonsingular by (i), so they are
its solution. By induction, every partition visited at $\lambda^\star$ has the same
solution and multipliers there, and all of them are valid at $\lambda^\star$.

Assume, as (iii) does, that the walk leaves $\lambda^\star$ after finitely many
flips. Now suppose some condition of the current partition is violated just below
$\lambda^\star$. It holds at $\lambda^\star$, so it is zero there with a violating
slope, which is an event at $\lambda^\star$. If that event is not dropped, the walk flips
again at $\lambda^\star$. If it is dropped, (ii) supplies an event at $\lambda^\star$
that is not. Either way the walk does not leave $\lambda^\star$ on that partition, so, when it
leaves, it does so with a partition that is valid just below it. That partition, like the valid start, stays valid down to the next turning point, because
by the same argument the first condition to fail on the segment announces itself by an
event that is not dropped. A valid partition satisfies the KKT conditions of (L), which
are sufficient because (L) is convex, so the segment is optimal for (L). Its image under
$P$ is then $w^\star(\lambda)$, by the first paragraph. Since $Px$ is affine on each
segment and the segments cover $(0, \infty)$ by (iv), every turning point of $w^\star$
is an end of a segment, that is, a turning point of the trace.

The converse fails, and harmlessly: the trace can have turning points at which $w^\star$
has none. An asset that crosses zero while the cap is slack is one example. One leg
reaches zero, and by \eqref{eq:legsum} with $\zeta = 0$ the other leg leaves zero at the
same $\lambda$, which leaves a segment of zero length.

\paragraph{(iv) Termination.}
The argument of Appendix~\ref{sec:proof} that leaving is permanent uses that every
condition is affine in $\lambda$ and that the walk stays on valid partitions, which (iii)
shows for (L), so it holds for (L) unchanged. A partition can recur only within a tie,
each tie is left after finitely many steps by hypothesis, and there are finitely many
partitions.

\paragraph{(v) Ties at which the cap binds.}
Let the cap hold at $\lambda^\star$ with $\zeta > 0$. A leg off zero, free or at its upper
bound, has a multiplier $r \le 0$, so by \eqref{eq:legsum} no asset has both legs off zero
in an optimiser of (L), which is therefore unique, as $w^\star$ is. Every asset with two
legs has a leg at zero with a positive multiplier: if its other leg is off zero, that
multiplier is $2\zeta + \pi > 0$ by \eqref{eq:idle}, and if both legs are at zero their
multipliers sum to $2\zeta > 0$. These leg bounds and the cap hold with nonzero
multipliers, so none of them fires at $\lambda^\star$ and all of them are among the rows
$E$ of the direction problem of Appendix~\ref{sec:proof}; by the linear independence
assumed, the multipliers at $\lambda^\star$ are unique too. A direction with $Pd = 0$
raises the two legs of each asset by the same amount, and a leg held by $E$ does not
move, so such a direction with $Ed = 0$ is zero. Hence $d\trans P\trans \Sig P d > 0$ for
every nonzero $d$ with $Ed = 0$, the direction problem is strictly convex, and its
complementarity matrix is positive definite by the argument given there. No dropped
event is among the tied ones, since an idle leg's multiplier is positive, and the cap's
events, which take precedence, cannot fire. The walk's choice is then the least-index
pivot in a fixed order of the pairs, and Murty's method terminates for any fixed order
\citep{murty1974}; so the walk leaves $\lambda^\star$ after finitely many steps.

\paragraph{What is not proved.}
Part (v) needs a cap that binds with a positive multiplier. Where the cap is slack, or
binds with a zero multiplier, as at its release, $\zeta = 0$, and \eqref{eq:legsum}
then gives that both legs of an asset held at zero then have zero multipliers, and so does an idle leg
whose partner is free. Nothing in $E$ then holds such an asset's legs, the direction
problem is flat along raising both, and its complementarity matrix is only positive
semidefinite. That matrix is sufficient, the class to which \citet{cottle1992} extend
least-index resolution of degeneracy; but a simple principal pivot can there meet a zero
pivot element, and the walk drops the idle legs' events rather than pivoting on them,
so it is no longer Murty's rule and the result of Appendix~\ref{sec:proof} does not
apply. Whether the walk leaves every such tie without revisiting a partition is open, and it is the one point at
which the lifted walk relies on its safeguards (Section~\ref{sec:degeneracy}): a revisited
partition stops the trace with a \code{CycleError}, and the iteration cap bounds it in
any case. Such ties are common, and on the stress families of
Section~\ref{sec:degeneracy} the walk leaves every one of them.

\end{appendices}

\bibliography{references}

\end{document}